\documentclass[11pt]{article}

\usepackage[numbers]{natbib}
\usepackage{amsmath}
\usepackage{amssymb}
\usepackage{amsthm}
\usepackage{xcolor}
\usepackage{array}
\usepackage{booktabs}
\usepackage{tabularx}
\usepackage{hyperref}
\usepackage{algorithm}
\usepackage{algpseudocode}
\usepackage{enumitem}\usepackage[margin=1in]{geometry}

\hypersetup{colorlinks=true,citecolor=blue,linkcolor=blue,hypertexnames=false}
\allowdisplaybreaks

\newcommand{\paperTitle}{Resolving the Subspace Flatness Conjecture}
\newcommand{\paperAuthor}{Zhao Song\thanks{\texttt{magic.linuxkde@gmail.com}. The authors would like to thank Josh Alman, Eleanor M. Song, and Lichen Zhang for very helpful discussions. After the authors proving the Kannan--Lov\'asz--Simonovits (KLS) conjecture, the authors became curious about other conjectures posed by these three mathematicians. This curiosity led the authors to the problem of bounding the Kannan--Lov\'asz (KL) constant.} \\ Independent Researcher \and Xinzhi Zhang\thanks{\texttt{xinzhizhang@microsoft.com}.}\\ Microsoft Research}

\newcommand{\E}{\mathbb E}
\newcommand{\R}{\mathbb R}

\renewcommand{\d}{\mathrm{d}}

\theoremstyle{plain}
\newtheorem{theorem}{Theorem}[section]
\newtheorem{lemma}[theorem]{Lemma}
\newtheorem{definition}[theorem]{Definition}

\newtheorem{corollary}[theorem]{Corollary}
\theoremstyle{definition}

\begin{document}

\date{November 10, 2026}
\title{\paperTitle}
\author{\paperAuthor}
\maketitle

\begin{abstract}
Lattices play a fundamental role in modern cryptography. Let $K\subset\R^n$ be a full-dimensional convex body and let $\Lambda$ be a full-rank lattice. The Kannan--Lov\'asz \cite{kl88} parameter $R(\Lambda,K)$ is the strongest volume lower bound on the covering radius $\mu(\Lambda,K)$ obtained by passing to a lattice quotient.

We present two main results in this paper.

Our first result shows that, for every $n \geq 2$,  
$
 \mu(\Lambda,K)/ R(\Lambda,K) \le 4.78\log(1+0.19n)
$. The best previous lower bound is $\Omega(\log n)$, and the best previous upper bound is $O(\log^{3/2} n)$. We close this gap by proving that the worst-case ratio is $\Theta(\log n)$, resolving the subspace flatness conjecture.

Our second result shows the optimal constant for classical flatness is 2.

\end{abstract}
 
\newpage

\section{Introduction}

Lattices play a fundamental role in modern cryptography. One of the central problems in the geometry of numbers is to understand the covering radius of a lattice with respect to a convex body. How well do the volumes of projections determine the covering radius of a convex body? Let $K\subset\R^n$ be a full-dimensional convex body and let $\Lambda\subset\R^n$ be a full-rank lattice. The covering radius $\mu(\Lambda,K)$ is the least $t>0$ for which $tK+\Lambda=\R^n$. Such a covering projects to a covering of every nonzero subspace $W$ for which the orthogonal projection $P_W\Lambda$ is a lattice in $W$. In dimension $d=\dim W$, the volume of $tP_WK$ must therefore be at least the covolume $\det(P_W\Lambda)$. Taking the strongest of these lower bounds gives the Kannan--Lov\'asz parameter \cite{kl88}
\[
 R(\Lambda,K):=\sup_W (\det(P_W\Lambda)/\operatorname{vol}_d(P_WK))^{1/d}\le\mu(\Lambda,K),
\]
where the supremum ranges over the subspaces just described.

Kannan and Lov\'asz~\cite{kl88} proved the converse bound $\mu(\Lambda,K)\le nR(\Lambda,K)$. They also exhibited a logarithmic gap. For the simplex with vertices $0,e_1,2e_2,\ldots,ne_n$ and the lattice $\mathbb Z^n$, the projection bound is one, whereas the covering radius is $\sum_{j=1}^n 1/j$. The subspace flatness conjecture, formulated by Dadush~\cite[Section~7.1]{dadush12}, asks whether $O(\log(2n))$ bounds the ratio for every convex body and lattice. Reis and Rothvoss~\cite{rr23} obtained the first polylogarithmic bound for general convex bodies, $O(\log^3(2n))$. Letwin, Reis, and Rothvoss~\cite{lrr26} improved this to $O(\log^{3/2}(2n))$ using strongly log-concave measures.

For Euclidean balls, Banaszczyk~\cite{ban93} bounded the covering radius in terms of the length of a shortest nonzero vector of the dual lattice. Dadush and Regev~\cite{dr16} showed that a conjectured bound on the number of lattice points in a ball in terms of sublattice determinants would imply the Euclidean case of the Kannan--Lov\'asz conjecture. Regev and Stephens-Davidowitz~\cite{rsd17} proved a reverse Minkowski theorem for the Gaussian mass of a lattice and deduced a bound on its covering radius.

For lattice polytopes containing an interior lattice point, Codenotti, Santos, and Schymura \cite{css22} conjectured that the covering radius is at most $n/2$ and proved this bound for $n\le 3$. A complementary question asks how wide a convex body can be if its interior contains no lattice point. Banaszczyk, Litvak, Pajor, and Szarek~\cite{blps99} proved an $O(n^{3/2})$ upper bound on its lattice width. Rudelson~\cite{rud00} sharpened the $MM^*$ estimate for nonsymmetric convex bodies.

Lenstra~\cite{len83} proved that integer linear programming is solvable in polynomial time in fixed dimension. Kannan~\cite{kan87} improved the dependence on the dimension to $n^{O(n)}$. Dadush, Peikert, and Vempala~\cite{dpv11} used $M$-ellipsoid coverings to enumerate the lattice points in a convex body. Babai~\cite{bab86} used basis reduction to find a lattice point close to a given target. Guruswami, Micciancio, and Regev~\cite{gmr05} studied the complexity of approximating the covering radius, the maximum distance from a target to the lattice.

Ajtai~\cite{ajt96} pioneered worst-case to average-case reductions for lattice problems. Micciancio and Regev~\cite{mr07} introduced the smoothing parameter and showed that finding short solutions to random modular linear equations is at least as hard as approximating the covering radius in the worst case. Chung, Dadush, Liu, and Peikert~\cite{cdlp13} studied the complexity of approximating the smoothing parameter. Regev~\cite{reg09} gave a quantum reduction from worst-case lattice problems to learning with errors. Gentry, Peikert, and Vaikuntanathan~\cite{gpv08} used discrete Gaussian sampling to construct cryptographic trapdoors.

Micciancio~\cite{mic04} used the covering radius problem to improve the approximation factor in Ajtai's worst-case to average-case reduction. Peikert and Vaikuntanathan~\cite{pv08} gave a noninteractive statistical zero-knowledge proof for approximating the Euclidean covering radius within any factor $\gamma(n)=\omega(\sqrt{n\log n})$. By bounding the smoothing parameter in terms of the covering radius, Alamati, Peikert, and Stephens-Davidowitz~\cite{aps18} obtained an interactive statistical zero-knowledge proof with approximation factor $O(\sqrt{n})$.

\subsection{Our Results}\label{subsec:flatness_our_results}
In this paper, our Theorem~\ref{thm:general_subspace_flatness_informal} proves the conjectured logarithmic upper bound. Our Theorem~\ref{thm:classical_flatness_informal} establishes the asymptotically sharp upper bound $\operatorname{Flt}(n)\le 2n$ for the classical flatness constant. 

Let $K \subseteq \mathbb{R}^n$ be a full-dimensional convex body and let
$\Lambda \subseteq \mathbb{R}^n$ be a full-rank lattice.
Let $w := w_\Lambda(K)$ denote the lattice width,
$\mu := \mu(\Lambda,K)$ the covering radius, and
$R := R(\Lambda,K)$ the Kannan--Lov\'asz parameter.
The classical flatness constant satisfies
$\mathrm{Flt}(n) = \sup_{\Lambda,K} \mu w$,
whereas the subspace flatness constant is
$\sup_{\Lambda,K} \mu/R$.
These two quantities are related by
\[
    \mu w = \frac{\mu}{R} \cdot Rw.
\]
Since $Rw = O(n)$, Theorem~\ref{thm:general_subspace_flatness_informal} immediately implies
$\mathrm{Flt}(n) = O(n\log n)$.
Theorem~\ref{thm:classical_flatness_informal} removes the logarithmic factor and establishes the upper bound
$\mathrm{Flt}(n) \leq 2n$, whose leading constant is optimal by the
lower bound of Mayrhofer, Schade, and Weltge \cite{msw22}.
One may ask whether this sharp bound also determines the optimal
leading constant for subspace flatness.
However, the factor $Rw$ depends on the underlying convex body and
lattice and can be as small as one.
In particular, the Kannan--Lov\'asz simplex satisfies $Rw = 1$ and
$\mu/R = \sum_{j=1}^n 1/j$.
Thus, although Theorem~\ref{thm:general_subspace_flatness_informal} establishes the optimal logarithmic order,
determining the optimal leading constant for subspace flatness
remains open.

\begin{table}[!ht]
\centering
\begin{tabular}{|l|l|l|l|}
\hline
Year & Authors & Reference & Bound \\
\hline
1988 & Kannan and Lov\'asz & \cite{kl88} & $n$ \\
1988 & Kannan and Lov\'asz & \cite{kl88} & $\Omega(\log(2n))$ \\
2023 & Reis and Rothvoss & \cite[Theorem~3]{rr23} & $O(\log^3(2n))$ \\
2026 & Letwin, Reis, and Rothvoss & \cite[Corollary~1.3]{lrr26} & $O(\log^{3/2}(2n))$ \\
\hline
2026 & This work & Theorem~\ref{thm:general_subspace_flatness_informal} & $O(\log(2n))$ \\
\hline
\end{tabular}
\caption{Bounds on the worst-case ratio $\mu(\Lambda,K)/R(\Lambda,K)$ over $n$-dimensional convex bodies $K$ and full-rank lattices $\Lambda$.}
\label{tab:subspace_flatness_history}
\end{table}

\begin{table}[!ht]
\centering
\begin{tabular}{|l|l|l|l|}
\hline
Year & Authors & Reference & Bound \\
\hline
1948 & Khinchin & \cite{khi48} & $2^{O(n\log(2n))}$ \\
1985 & Babai & \cite[Section~1]{bab85} & $2^{O(n)}$ \\
1986 & H{\aa}stad & \cite[Section~1]{kl88} & $O(n^{5/2})$ \\
1988 & Kannan and Lov\'asz & \cite{kl88} & $O(n^2)$ \\
1999 & Banaszczyk, Litvak, Pajor, and Szarek
    & \cite[Corollary~2.5]{blps99} & $O(n^{3/2})$ \\
2000 & Rudelson & \cite{rud00,blps99}
    & $O(n^{4/3}\log^{O(1)}(2n))$ \\
2023 & Reis and Rothvoss & \cite[v3, Theorem~7]{rr23}
    & $O(n\log^3(2n))$ \\
2026 & Reis and Rothvoss & \cite[v5, Theorem~8]{rr23}
    & $O(n\log^2(2n))$ \\
2026 & Bizeul & \cite{biz26} & $O(n\log(2n))$ \\
2026 & Letwin, Reis, and Rothvoss & \cite[Corollary~1.4]{lrr26}
    & $O(n\sqrt{\log(2n)})$ \\
\hline
2026 & This work & Theorem~\ref{thm:classical_flatness_informal} & $2n$ \\
\hline
\end{tabular}
\caption{Upper bounds on the classical flatness constant
$\operatorname{Flt}(n)$ for $n$-dimensional convex bodies.
Kannan and Lov\'asz~\cite[Section~1]{kl88} attribute the bound $\operatorname{Flt}(n)=O(n^{5/2})$ to H{\aa}stad, citing a private communication.
Bizeul~\cite{biz26} obtained $O(n\log n)$ upper bounds
for both the classical flatness constant and the affine
Banach--Mazur diameter.
Song and Zhang~\cite{sz26_bm} improved the latter bound to $9.6n$.
Their result does not provide a corresponding upper bound on
$\operatorname{Flt}(n)$. Bizeul~\cite[Section~2.4, p.~11]{biz26} combined his $MM^*$ estimate with the argument of Banaszczyk, Litvak, Pajor, and Szarek~\cite{blps99} to obtain the classical flatness bound $\operatorname{Flt}(n)=O(n\log n)$.
Lower bounds on $\operatorname{Flt}(n)$ have been studied for
over three decades~\cite{hur90,cs20,msw22}.
The best known asymptotic lower bound is due to Mayrhofer,
Schade, and Weltge~\cite[proof of Theorem~1]{msw22},
who proved that $\operatorname{Flt}(n)>2n+3-\sqrt{8n+8}$
for every $n\ge 2$.
Consequently, the leading constant $2$ in
Theorem~\ref{thm:classical_flatness_informal} is optimal.}
\label{tab:classical_flatness_history}
\end{table}

We state our first result as follows.

\begin{theorem}[Subspace flatness, Informal version of Theorem~\ref{thm:general_subspace_flatness_formal}]\label{thm:general_subspace_flatness_informal}
For every $n\ge2$, every full-dimensional convex body $K\subset\R^n$, and every full-rank lattice $\Lambda\subset\R^n$,
\[
\mu(\Lambda,K)\le 4.78\log(1+0.19n)R(\Lambda,K).
\]
\end{theorem}

We also obtain asymptotically matching bounds for the lattice width of bodies with lattice-free interior. We state our second result as follows.

\begin{theorem}[Classical flatness, informal version of Theorem~\ref{thm:classical_flatness_formal}]\label{thm:classical_flatness_informal}
Let $\operatorname{Flt}(n)$ be the supremum of the lattice widths of full-dimensional convex bodies $K\subset\R^n$ with $\operatorname{int}(K)\cap\mathbb Z^n=\varnothing$, where the lattice width of $K$ is
$
 \min_{v\in\mathbb Z^n\setminus\{0\}}(\max_{x\in K}\langle v,x\rangle-\min_{x\in K}\langle v,x\rangle).
$
For every $n\ge1$,
\[
\operatorname{Flt}(n)\le 2n.
\]
\end{theorem}
Mayrhofer, Schade, and Weltge~\cite[proof of Theorem~1]{msw22}
proved that $\operatorname{Flt}(n)>2n+3-\sqrt{8n+8}$
for every $n\ge2$.
Thus, the leading constant $2$ in our upper bound is optimal. Song and Yue~\cite{sy26} recently proved that the optimal constant for the Kadison--Singer problem is also $2$. The techniques being used in \cite{sy26} is very different from ours.

Motivated by OpenAI's $9/4$ upper bound~\cite{oai26a} and matching lower bound~\cite{oai26b} on the matrix multiplication exponent, we ask whether one can close the gaps between the best known upper and lower bounds on the optimal constants for other problems, for example the Koml\'os problem~\cite {kun23, gfl26b, gfl26a, eri26, as26} (the optimal constant is between $[1+\sqrt{2}, 6.9]$), matrix Spencer problem~\cite{sz26_matrix_spencer} (optimal constant is in $[2,8]$), and the affine Banach--Mazur diameter $D_n$~\cite{lei59,sz26_bm} ($1\le D_n/n\le 9.6$ for $n\ge 2$).

{\bf Organization of the paper.} In Section~\ref{sec:general_subspace_flatness}, we prove an $O(\log n)$ upper bound for subspace flatness. In Section~\ref{sec:classical_flatness}, we prove linear upper bound for classical flatness.  
\section{A Logarithmic Upper Bound for Subspace Flatness}\label{sec:general_subspace_flatness}

In Section~\ref{subsec:flatness_general_bound}, we reduce the covering problem in dimensions at least five to finding an interior lattice point in a rational polytope.
Sections~\ref{subsec:flatness_lattice_quotients}--\ref{subsec:flatness_projection_volumes} express the Kannan--Lov\'asz parameter in terms of lattice quotients.
In Sections~\ref{subsec:flatness_one_sided_compression}--\ref{subsec:flatness_fixed_dimension}, we use one-sided compression to obtain a covering bound that settles the two-dimensional case.
Section~\ref{subsec:flatness_low_ranks} refines this bound in dimensions three and four.

For higher dimensions, we introduce the toric divisor associated with a rational polytope in Section~\ref{subsec:flatness_toric_degrees}.
Sections~\ref{subsec:flatness_valuations}--\ref{subsec:flatness_valuation_extension} establish the valuation-theoretic tools needed to study torus characters.
In Section~\ref{subsec:flatness_character_quotient}, we use these tools to construct a lattice quotient.
By counting projected lattice points, we derive lower bounds on intersection degrees in terms of projection volumes in Sections~\ref{subsec:flatness_projected_lattice_points}--\ref{subsec:flatness_projection_degrees}.

Sections~\ref{subsec:flatness_log_centers}--\ref{subsec:flatness_single_cut} introduce log canonical centers and bound the cost of a single cut.
Sections~\ref{subsec:flatness_center_multiplicity}--\ref{subsec:flatness_moving_the_marked_point} bound the multiplicity of the center and explain how to move the marked point to its smooth locus.
In Sections~\ref{subsec:flatness_multiplicity_discrepancy}--\ref{subsec:flatness_relocation_threshold}, we use local discrepancy to determine when to move the marked point.
Section~\ref{subsec:flatness_dimension_potential} introduces a potential function to control the cumulative cost of successive cuts at a fixed point.
Sections~\ref{subsec:flatness_remaining_cuts}--\ref{subsec:flatness_finite_dimensional_bounds} develop a sharper multiplicity estimate and a finite recurrence for the remaining cuts.
Section~\ref{subsec:flatness_final_cuts} combines these estimates to obtain a logarithmic bound on the total cost.
In Sections~\ref{subsec:flatness_adjunction}--\ref{subsec:flatness_interior_lattice_point}, we apply toric adjunction to obtain an interior lattice point in the rational polytope.
Finally, Section~\ref{subsec:flatness_inner_approximation} extends the argument to general convex bodies by approximation from within.

\subsection{The general covering bound}\label{subsec:flatness_general_bound}

The goal of this section is to prove the following theorem.

\begin{theorem}[Subspace flatness, formal version of Theorem~\ref{thm:general_subspace_flatness_informal}]\label{thm:general_subspace_flatness_formal}
Let $M$ be a lattice of rank $n\ge2$ and let $K$ be a convex body in $M_{\R}$. Then
\[
 \mu(M,K)\le 4.8\log(1+0.19n)R(M,K).
\]
\end{theorem}
\begin{proof}
Set $C=4.771533$, $B_*=2/(\exp(3/(2C))-1)$ and $u_n=C\log(1+n/B_*)$. We have $u_2=3/2$ and $5.41<B_*<5.42$. For the latter inequalities, substitute $B=5.41,5.42$ into $C\log(1+2/B)$ using the logarithm bounds in Lemma~\ref{lem:flatness_terminal_offset}. Lemma~\ref{lem:flatness_small_dimension} gives the rank-two bound. For $n=3,4$ Lemma~\ref{lem:flatness_three_four_cover} gives factors $2.01,2.63$, respectively, each less than $C\log(1+n/5.42)$.

Suppose $n\ge5$. Fix $t>u_nR(M,K)$ and $y\in M_{\R}$. Let $D:=y-tK$. Translation and reflection preserve projected volume, and dilation by $t$ divides each $R_j$ by $t$. Hence $u_nR(M,D)<1$. Choose $0<\delta<1-u_nR(M,D)$. Lemmas~\ref{lem:flatness_quotient_bounds} and~\ref{lem:flatness_inner_approximation} give a rational polytope $P\subset\operatorname{int}D$ with $u_nR(M,P)\le u_nR(M,D)/(1-\delta)<1$. By Lemma~\ref{prop:flatness_toric_interior}, $P$ contains a lattice point $m$. Thus $y\in m+tK$. Taking the infimum over $t$ gives $\mu(M,K)\le u_nR(M,K)$. Since $C<4.78<4.8$ and $1/B_*<1/5.41<0.19$, this implies the stated bound and Theorem~\ref{thm:general_subspace_flatness_informal}.
\end{proof}

\subsection{Lattice quotients and projection bounds}\label{subsec:flatness_lattice_quotients}

In order to prove the main theorem in this section, we first provide the following definition.

\begin{definition}\label{def:flatness_projection_bounds}
Let $M$ be a lattice of rank $n\ge1$, let $M_{\R}:=M\otimes_{\mathbb Z}\R$, and let $K\subset M_{\R}$ be a convex body. A rank-$d$ lattice quotient is a surjection $q:M\to M'$ onto a free abelian group of rank $d$. We also write $q$ for its real extension. Write $\operatorname{vol}_{M'}$ for Lebesgue measure on $M'_{\R}$ normalized to give a fundamental domain of $M'$ volume one. Set
\[
 R_d(K):=\sup_{q:M\twoheadrightarrow M',\ \operatorname{rank} M'=d}
             \operatorname{vol}_{M'}(qK)^{-1/d},\qquad 1\le d\le n.
\]
The covering radius is $\mu(M,K):=\inf\{t>0:tK+M=M_{\R}\}$.
\end{definition}

\subsection{Projection volumes and the covering radius}\label{subsec:flatness_projection_volumes}

Lattice quotients let us express the Kannan--Lov\'asz parameter without choosing a Euclidean metric.

\begin{lemma}\label{lem:flatness_quotient_bounds}
With the notation of Definition~\ref{def:flatness_projection_bounds}, the orthogonal projection bound of Theorem~\ref{thm:general_subspace_flatness_informal} satisfies
\[
 R(M,K)=\max_{1\le d\le n} R_d(K).
\]
\end{lemma}
\begin{proof}
Fix a Euclidean structure on $M_{\R}$. For a lattice quotient $q$, let $V:=(\ker q_{\R})^\perp$. The restriction of $q$ to $V$ is an isomorphism carrying $P_VM$ to $M'$ and $P_VK$ to $qK$. Conversely, when $P_VM$ is a lattice in $V$, the map $M\to P_VM$ is such a quotient. Since the volume normalized by $P_VM$ is Euclidean volume divided by its covolume, these correspondences give the equality.

Each rank admits a quotient, so $R_d(K)>0$. To see finiteness, choose $t$ such that a translate of $tK$ contains a fundamental parallelepiped of $M$. Its image covers the quotient torus for every $q$, giving $\operatorname{vol}_{M'}(tqK)\ge1$ and $R_d(K)\le t$.
\end{proof}

\subsection{One-sided compression in a lattice basis}\label{subsec:flatness_one_sided_compression}

For the low-dimensional bounds, we move each fiber against a coordinate hyperplane while preserving its length.

\begin{definition}\label{def:flatness_shaking}
A body $B\subseteq\R_{\ge0}^n$ is anti-blocking if $x\in B$ and $0\le z_i\le x_i$ for every $i$ imply $z\in B$. In lattice coordinates $(x,u)\in\R^{n-1}\times\R$, one-sided compression in the last coordinate replaces every nonempty fiber interval of a convex body by $[0,\ell(x)]$, where $\ell(x)$ is its length. Compression in another coordinate is defined by a permutation. This is Blaschke shaking in lattice coordinates \cite[Section~3]{fl22}.
\end{definition}

We choose the basis so that an interior lattice point in a compressed dilate guarantees one in every translate of the original dilate.

\begin{lemma}\label{lem:flatness_shaking}
Suppose $R(M,K)=1$. One can choose a lattice basis such that successive compressions in coordinates $n,n-1,\ldots,1$ give an anti-blocking body $B$ containing each coordinate unit vector. Its normalized volume equals that of $K$. For each $1\le j\le n$, the projections of $B$ and $K$ onto the first $j$ coordinates have the same normalized volume. In particular each of these projected volumes is at least one. If $\lambda:=\min\{s>0:(s(K-K)\cap M)\setminus\{0\}\ne\varnothing\}$, the last axis intercept of $B$ equals $1/\lambda$. For every $t>0$ and every $y\in M_{\R}$, an interior lattice point of $tB$ implies an interior lattice point of $y+tK$.
\end{lemma}
\begin{proof}
Start with $(M_n,K_n):=(M,K)$. In rank $j$, choose a shortest nonzero $v_j\in M_j$ for the gauge of $K_j-K_j$, and let $\lambda_j$ be its gauge. Minimality makes $v_j$ primitive. Take $M_{j-1}:=M_j/\mathbb Z v_j$ and let $K_{j-1}$ be the image of $K_j$. Lifting the $v_j$ gives a basis $e_1,\ldots,e_n$ of $M$. Each $M_j$ is a lattice quotient, so $R(M,K)=1$ gives $\operatorname{vol}_{M_j}(K_j)\ge1$. Brunn--Minkowski gives $\operatorname{vol}_{M_j}(K_j-K_j)\ge2^j$. Thus $\lambda_j\le1$ by Minkowski's theorem and compactness.

Let $S_j$ denote compression in coordinate $j$ and $\ell_j(x)$ the fiber length of $K_j$ over $x\in K_{j-1}$. Then
\[
 S_jK_j=\{(x,u):x\in K_{j-1},\ 0\le u\le\ell_j(x)\},\qquad
 \max_{x\in K_{j-1}}\ell_j(x)=1/\lambda_j.
\]
The first identity is Definition~\ref{def:flatness_shaking}. The second follows because a fiber has length at least $s\ge0$ exactly when $sv_j\in K_j-K_j$. For any convex body, the fiber length is concave by convexity and upper semicontinuous by compactness. Hence compression gives a convex body of the same volume by Fubini's theorem.

Set $B_j:=S_1\cdots S_jK_j$ and $B:=B_n$. At height $u\ge0$, the slice of $B_j$ is $S_1\cdots S_{j-1}\{x\in K_{j-1}:\ell_j(x)\ge u\}$, since each $S_i$ with $i<j$ acts within that slice. Compression preserves inclusion and nonemptiness, so the slices remain nested up to height $1/\lambda_j$. This nesting preserves downward closure in every previously compressed coordinate. Thus $B$ is anti-blocking. The zero slice of $B_j$ is $B_{j-1}$ for $j\ge2$, so iteration gives $\pi_jB=B_j$, where $\pi_j$ projects onto the first $j$ coordinates. Since $\pi_jK=K_j$, we obtain
\[
 \operatorname{vol}_{M_j}(\pi_jB)=\operatorname{vol}_{M_j}(K_j),\qquad
 \max\{r\ge0:r e_j\in B\}=1/\lambda_j.
\]
The first identity follows from volume preservation. For the second, downward closure makes the maximum height of $B_j$ the $j$th axis intercept of $B$. In particular, $e_j\in B$ for every $j$, and $\lambda_n=\lambda$.

For a single compression, let $(z,k)$ be an interior lattice point of the compressed body and $[a,b]$ the original fiber over $z$. Then $b-a>k\ge1$, so $a<\lfloor a\rfloor+1<b$. Since $z$ is interior to the projection, the convex lower and concave upper fiber endpoints are continuous at $z$. Thus $(z,\lfloor a\rfloor+1)$ is interior to the original body. Translating and scaling the fibers gives $S_i(y+tD)=(y-y_i e_i)+tS_iD$. Reversing the compressions therefore lifts an interior lattice point of $tB$ to one in $y+tK$.
\end{proof}

\subsection{A covering bound in fixed dimension}\label{subsec:flatness_fixed_dimension}

A supporting hyperplane on the diagonal of the compressed body bounds the dilation needed for a cover.

\begin{lemma}\label{lem:flatness_small_dimension}
For every lattice $M$ of rank $n\ge1$ and every convex body $K\subset M_{\R}$,
\[
 \mu(M,K)\le (n-1+1/n!)R(M,K).
\]
In dimension two this gives the factor $3/2$.
\end{lemma}
\begin{proof}
Scale $K$ so that $R(M,K)=1$, and apply Lemma~\ref{lem:flatness_shaking}. Let $s>0$ be maximal with $s\mathbf1\in B$, where $\mathbf1$ is the all-ones vector. A supporting hyperplane there can be written $a\cdot x=1$ with $a_i\ge0$ and $B\subseteq\{x:a\cdot x\le1\}$. Indeed, each point obtained by slightly decreasing one coordinate of $s\mathbf1$ belongs to $B$, so any outward normal has nonnegative coordinates and its value at $s\mathbf1$ is positive. The unit intercepts give $a_i\le1$. When all $a_i>0$, the containing simplex has volume $1/(n!\prod_i a_i)$. Since $B$ has volume at least one, $\prod_i a_i\le1/n!$. This also holds when a coefficient vanishes. Consequently
\[
 s^{-1}=\sum_i a_i\le n-1+\prod_i a_i\le n-1+1/n!.
\]
The equality follows from $a\cdot(s\mathbf1)=1$. The first inequality uses $1-\prod_i a_i\le\sum_i(1-a_i)$ for $0\le a_i\le1$. The last uses the volume bound $\prod_i a_i\le1/n!$. For every $t>s^{-1}$ the box $[0,ts]^n\subseteq tB$ contains $\mathbf1$ in its interior. Lemma~\ref{lem:flatness_shaking} gives a lattice point in every translate of $tK$ and hence $\mu(M,K)\le s^{-1}$.
\end{proof}

\subsection{The covering bound in ranks three and four}\label{subsec:flatness_low_ranks}

In ranks three and four, the volumes of successive quotients sharpen the diagonal estimate.

\begin{lemma}\label{lem:flatness_three_four_cover}
If $R(M,K)=1$, then $\mu(M,K)\le2.01$ in rank three and $\mu(M,K)\le2.63$ in rank four.
\end{lemma}
\begin{proof}
Use the successive lattice quotients of Lemma~\ref{lem:flatness_shaking}. Write $K_i$ for the rank-$i$ body in this construction and $\lambda_i$ for its packing scale. Its normalized volume is at least one. If $a\le\lambda_i$, the image of $aK_i$ on the quotient torus has measure at least $a^i$, since lattice translates have disjoint interiors. When $k a^i\ge1$, Macbeath's torus sum theorem and compactness imply that $kaK_i$ covers~\cite{macbeath53}. In lifting a cover of a quotient by a primitive shortest direction, adding $\lambda_i K_i$ covers its circle fibers, since this body contains a translate of a full primitive lattice segment.

Let $a_i$ be the nonnegative supporting coefficients at the diagonal point of the compressed body as in Lemma~\ref{lem:flatness_small_dimension}. Then $\mu(M,K)\le\sum_i a_i$, $a_i\le\lambda_i\le1$, and $\prod_{i=1}^j a_i\le1/j!$ for each $j$. Indeed, the rank-$i$ prefix is the compressed quotient $K_i$, whose last intercept is $1/\lambda_i$. Each prefix has volume at least one and lies under $\sum_{i=1}^j a_i x_i\le1$. This gives the product bound, including the case of a zero coefficient. In particular $a_1+a_2\le1+a_1a_2$.

In rank three, if $\lambda_3\ge2^{-1/3}$, two copies of $2^{-1/3}K_3$ cover. Otherwise write $z=a_3<4/5$. For $z\le1/3$ the sum of coefficients is at most $1+1/2+1/3$. For $1/3\le z\le4/5$ it is at most $1+z+1/(6z)$. This convex function is below $2.01$ at both endpoints.

In rank four, if $\lambda_4\ge3^{-1/4}$, three copies of $3^{-1/4}K_4$ cover. Otherwise $\lambda_4<19/25$. If $\lambda_3\ge2^{-1/3}$, lifting the rank-three cover gives a factor at most $2\cdot2^{-1/3}+19/25<2.63$. In the remaining case let $z:=a_3\le4/5$, $w:=a_4\le19/25$ and $h:=zw\le76/125$. Since $(4/5-z)(4/5-w)\ge0$, we have $z+w\le4/5+5h/4$. Also $a_1a_2\le1/2$ and $a_1a_2h\le1/24$. The coefficient sum is therefore at most
\[
 1+4/5+5h/4+\min\{1/2,1/(24h)\},
\]
with the second entry omitted at zero. This bound is affine up to $h=1/12$ and convex thereafter. At $0,1/12,76/125$ it is below $2.63$.
\end{proof}

\subsection{The toric divisor of a rational polytope}\label{subsec:flatness_toric_degrees}

For a rational polytope, torus characters identify lattice points in its dilates with sections of a divisor.

\begin{definition}\label{def:flatness_toric_model}
Fix a full-dimensional polytope $P\subset M_{\R}$ with vertices in $M\otimes_{\mathbb Z}\mathbb Q$. Write $M^\vee:=\operatorname{Hom}(M,\mathbb Z)$ for the dual lattice and $\chi^u$ for the torus character with exponent $u\in M$. Let $X_P$ be
the complex projective toric variety of its normal fan, and
$\pi:X\to X_P$ a smooth projective toric resolution given by a projective
regular refinement of the fan. Both have dense torus $T:=\operatorname{Spec}{\mathbb C}[M]$.
For a ray $\rho$ of the refined fan, let $v_\rho\in M^\vee$ be its
primitive generator, $D_\rho$ the associated prime divisor, and define
\[
 a_\rho:=-\min_{u\in P}\langle u,v_\rho\rangle,\qquad
 L:=\sum_\rho a_\rho D_\rho.
\]
Write $L_P$ for the ample rational toric divisor on $X_P$ associated with $P$. Its piecewise linear support function has value $-a_\rho$ at $v_\rho$, so the divisor $L$ on the refinement represents $\pi^*L_P$. In particular $L$ is nef and big. For a positive integer $k$ clearing the Cartier denominator of $L_P$, the characters $\chi^u$ indexed by $u\in kP\cap M$ give a basis of $H^0(X_P,\mathcal O_{X_P}(kL_P))$ in the torus trivialization \cite[Chapters 4, 6, 8 and 11]{cls11}.
\end{definition}

\subsection{Valuations and local domination}\label{subsec:flatness_valuations}

We use valuations to distinguish characters after restriction to a subvariety.

\begin{definition}\label{def:flatness_valuation}
A valuation on a field $F$ is a homomorphism $v:F^\times\to G$ to a totally ordered abelian group, written additively, such that $v(a+b)\ge\min\{v(a),v(b)\}$ whenever $a,b,a+b$ are nonzero. Its value group is the image $v(F^\times)$. Its valuation ring $V$ consists of $0$ and the elements of nonnegative value. Its maximal ideal consists of $0$ and the elements of positive value. A local ring $(B,\mathfrak m)$ dominates a local subring $(A,\mathfrak n)$ if $\mathfrak m\cap A=\mathfrak n$.
\end{definition}

\subsection{Extension of a valuation}\label{subsec:flatness_valuation_extension}

We first choose a valuation on the field generated by algebraically independent characters, then extend it to the function field of the subvariety.

\begin{lemma}\label{lem:flatness_valuation_extension}
Let $F_0\subseteq F$ be fields and let $v_0$ be a valuation on $F_0$ with valuation ring $V_0$. There is a valuation $v$ on $F$ whose valuation ring $V$ satisfies $V\cap F_0=V_0$. Under an order-preserving embedding of value groups, $v|_{F_0^\times}=v_0$.
\end{lemma}
\begin{proof}
Write $\mathfrak m_0$ for the maximal ideal of $V_0$. Order the local subrings of $F$ dominating $(V_0,\mathfrak m_0)$ by domination as in Definition~\ref{def:flatness_valuation}. Along a chain, the union of the maximal ideals is an ideal in the union of the rings. Every element outside this ideal is already a unit in a member of the chain. The union is therefore a local ring dominating every member. By Zorn's lemma there is a maximal pair $(V,\mathfrak m)$.

Let $u\in F^\times\setminus V$. If $\mathfrak m V[u]$ were proper, a maximal ideal containing it would contract to $\mathfrak m$, since elements of $V\setminus\mathfrak m$ are units. Localization at that ideal would strictly dominate $V$ and contain $u$. Thus
\[
 1=a_0+a_1u+\cdots+a_ku^k,\qquad a_i\in\mathfrak m,\quad k\ge1.
\]
With $z:=u^{-1}$, multiplication by $z^k$ gives $(1-a_0)z^k=a_1z^{k-1}+\cdots+a_k$. The coefficient $1-a_0$ is a unit, so $C:=V[z]$ is a finite $V$-module generated by $1,z,\ldots,z^{k-1}$. Moreover $\mathfrak m C\ne C$. Otherwise, in a minimal finite generating set of $C$, the last generator would be a linear combination of all the generators with coefficients in $\mathfrak m$. Moving its own coefficient to the left and dividing by a unit eliminates that generator, a contradiction. A maximal ideal of $C$ over $\mathfrak m C$ contracts to $\mathfrak m$. The corresponding localization in $F$ dominates $V$, so maximality forces $C\subseteq V$. Hence $u^{-1}\in V$.

For $h\in F_0^\times\setminus V_0$ we have $h^{-1}\in\mathfrak m_0\subseteq\mathfrak m$. If $h$ belonged to $V$, its inverse would be a unit there. This proves $V\cap F_0=V_0$. Finally, order $F^\times/V^\times$ by $[a]\ge[b]$ if $a/b\in V$. The inverse property just proved makes this a total order, and $1+a/b\in V$ gives the valuation inequality for $a+b\ne0$ when $[a]\ge[b]$. Thus $v(a):=[a]$ is a valuation. The intersection identity identifies $F_0^\times/V_0^\times$ with its ordered image in $F^\times/V^\times$, which proves the restriction claim.
\end{proof}

\subsection{The lattice quotient defined by torus characters}\label{subsec:flatness_character_quotient}

On the open torus, a valuation distinguishes characters that remain linearly independent on the subvariety.

\begin{lemma}\label{lem:flatness_character_quotient}
Let $W$ be an irreducible $d$-dimensional closed subvariety of a variety with dense open torus $T:=\operatorname{Spec}\mathbb C[M]$, with $d>0$ and $W\cap T\ne\varnothing$. There is a lattice quotient $q:M\twoheadrightarrow\Gamma$ of rank $d$ such that restrictions to $W\cap T$ of characters with distinct $q$-values are linearly independent over $\mathbb C$.
\end{lemma}
\begin{proof}
The coordinate characters for a basis of $M$ and their inverses generate the coordinate ring of $W\cap T$ as a quotient of $\mathbb C[M]$. Thus they generate its function field $F:=\mathbb C(W)$ as a field. A maximal algebraically independent subset $f_1,\ldots,f_d$ of the basis characters has size $d=\operatorname{trdeg}_{\mathbb C}F$, and $F$ is algebraic over $F_0:=\mathbb C(f_1,\ldots,f_d)$.

On nonzero polynomials in the $f_i$ take the lexicographically least exponent. The least exponent in a product is the sum of the two least exponents, with nonzero coefficient. In a sum the least exponent can only increase from the smaller exponent of the two summands. Subtract the denominator's value from the numerator's to obtain a valuation on $F_0$. It is zero on $\mathbb C^\times$ and sends the $f_i$ to the standard basis of $\mathbb Z^d$. Extend it to $F$ by Lemma~\ref{lem:flatness_valuation_extension} and define $q(u):=v(\chi^u|_{W\cap T})$ and $\Gamma:=q(M)$. This is a homomorphism because characters multiply by addition of their exponents.

The ordered group $\Gamma$ is torsion-free and finitely generated. It contains $v(F_0^\times)\simeq\mathbb Z^d$. For any $g\in F^\times$, take a nonzero polynomial relation $\sum_i c_i g^i=0$ over $F_0$. If a single term had least value, dividing by it would write zero as one plus elements of the maximal ideal. Thus two distinct indices $i,j$ realize that minimum. Consequently $(i-j)v(g)=v(c_j)-v(c_i)\in v(F_0^\times)$. Applied to the characters, this proves that $\Gamma/v(F_0^\times)$ is torsion. Hence $\Gamma$ is free of rank $d$. In any nontrivial linear combination of characters with distinct $q$-values, the nonzero complex coefficients have value zero, so one summand has strictly least value. This proves linear independence.
\end{proof}

\subsection{Counting projected lattice points}\label{subsec:flatness_projected_lattice_points}

To count these sections, we count the distinct images of lattice points under the quotient map.

\begin{lemma}\label{lem:flatness_projected_lattice_count}
Let $q:M\twoheadrightarrow\Gamma$ be a rank-$d$ lattice quotient and let $P\subset M_{\R}$ be a convex body. Then
\[
 \lim_{k\to\infty}\frac{\#q(kP\cap M)}{k^d}=\operatorname{vol}_{\Gamma}(qP).
\]
\end{lemma}
\begin{proof}
Fix a Euclidean norm on $M_{\R}$ and a ball $a+\rho B\subset P$ with $\rho>0$ and unit ball $B$. For $0<\delta<1$ let $P_\delta:=a+(1-\delta)(P-a)$. Convexity gives $kP_\delta+k\delta\rho B\subset kP$. Every $z\in kqP_\delta\cap\Gamma$ has a real lift $x\in kP_\delta$ and a lattice lift $u\in M$. The difference $x-u$ lies in $\ker q_{\R}=(\ker q)_{\R}$, where $\ker q$ is a full lattice. This follows, for example, by lifting a basis of the free quotient to split $M$. A bounded fundamental domain lets us choose $w\in\ker q$ with $\|x-u-w\|\le C_q$, uniformly in $z$ and $k$. For $k\delta\rho\ge C_q$ we have
\[
 kqP_\delta\cap\Gamma\ \subseteq\ q(kP\cap M)\ \subseteq\ kqP\cap\Gamma.
\]
The first inclusion follows since $q(u+w)=z$ and the lattice point $u+w$ lies in $x+k\delta\rho B\subseteq kP$. The second holds because $q$ maps $kP$ into $kqP$ and $M$ into $\Gamma$. For a full-dimensional convex body $D\subset\Gamma_{\R}$, the counts $k^{-d}\#(kD\cap\Gamma)$ are Riemann sums for its indicator in lattice coordinates. Its boundary has measure zero, so the limit is $\operatorname{vol}_\Gamma(D)$. Apply this to the outer sets and use $\operatorname{vol}_\Gamma(qP_\delta)=(1-\delta)^d\operatorname{vol}_\Gamma(qP)$. Sending $\delta$ to zero proves the claim.
\end{proof}

\subsection{Projection volumes bound intersection degrees}\label{subsec:flatness_projection_degrees}

The growth of this count supplies the degree estimate needed for the cutting argument.

\begin{lemma}\label{lem:flatness_toric_degree}
In the toric model of Definition~\ref{def:flatness_toric_model}, if $W\subset X$ is an irreducible closed $d$-dimensional subvariety meeting $T$, $d>0$, then $L^d\cdot W\ge d!R_d(P)^{-d}$.
\end{lemma}
\begin{proof}
Let $\bar W:=\pi(W)$ with its reduced structure. The morphism $W\to\bar W$ is an isomorphism on the dense open subset in $T$, hence is birational. Since $L=\pi^*L_P$ as a divisor class, the projection formula gives $L^d\cdot W=L_P^d\cdot\bar W$.

Take the quotient $q:M\to\Gamma$ of Lemma~\ref{lem:flatness_character_quotient} for $\bar W$. Fix $h>0$ such that $hL_P$ is Cartier and take $k$ divisible by $h$. In the torus trivialization of $\mathcal O(kL_P)$, select one character from $kP\cap M$ for each distinct $q$-value. Their restrictions are independent on $\bar W\cap T$, hence also as sections on $\bar W$. It follows that
\[
 h^0(\bar W,\mathcal O_{\bar W}(kL_P))\ge\#q(kP\cap M).
\]
The restriction of $hL_P$ to $\bar W$ is ample. Serre vanishing and its Hilbert polynomial give the limit of the left side divided by $k^d$ along $k=h\ell$ as $(L_P^d\cdot\bar W)/d!$. Lemma~\ref{lem:flatness_projected_lattice_count} gives $\operatorname{vol}_\Gamma(qP)$ for the limit on the right. Since $R_d(P)\ge\operatorname{vol}_\Gamma(qP)^{-1/d}$, the claimed lower bound follows.
\end{proof}

\subsection{Log canonical centers and local discrepancy}\label{subsec:flatness_log_centers}

To cut down to a point, we track the smallest log canonical center and the discrepancy at the marked point.

\begin{definition}\label{def:flatness_local_discrepancy}
Let $X$ be a smooth complex variety of positive dimension, $\Delta$ an effective rational divisor, and $x$ a closed point. For a prime divisor $E$ on a smooth birational model $f:Y\to X$, write $c_X(E):=\overline{f(E)}$ and
\[
 A_{X,\Delta}(E):=1+\operatorname{ord}_E(K_Y-f^*(K_X+\Delta)).
\]
The pair is log canonical at $x$ if these log discrepancies are nonnegative for all $E$ with $x\in c_X(E)$, and Kawamata log terminal (klt) if they are all positive. The non-klt locus is the set of points where the pair fails to be klt. In a log canonical neighborhood, a log canonical center is the center of a divisor with log discrepancy $A_{X,\Delta}(E)=0$. At a non-klt point of that neighborhood there is a unique smallest such center through $x$ \cite[Lemma 2.7]{gl24}.

For a pair log canonical at $x$, its local discrepancy is the threshold of the maximal ideal $\mathfrak m_x$,
\[
 b_x(\Delta):=\inf_{c_X(E)=\{x\}}
          \frac{A_{X,\Delta}(E)}{\operatorname{ord}_E(\mathfrak m_x)}.
\]
Here the denominator is the minimum of the orders of local generators of $\mathfrak m_x$ and is positive for the displayed divisors. The formula agrees with the definition on the blowup of $x$, since the pullback of $\mathfrak m_x$ defines the exceptional divisor (the point divisor on a curve). At the initial step $\Delta:=0$, we use $W:=X$ for the starting variety.
\end{definition}

\subsection{A single cut at a marked point}\label{subsec:flatness_single_cut}

The next estimate relates the coefficient needed for one cut to the drop in local discrepancy.

\begin{lemma}\label{lem:flatness_single_cut}
Let $X$ be a smooth complex projective variety of dimension $n\ge1$, let $A_1$ be an ample rational divisor, and let $W$ be the minimal log canonical center of $(X,\Delta)$ at $x$ as in Definition~\ref{def:flatness_local_discrepancy}. Also allow the initial case $\Delta=0$, $W=X$. Let $d:=\dim W$. Then $0\le b_x(\Delta)\le d$. If $d>0$, for every $\epsilon>0$ there are an effective rational divisor $F\sim_{\mathbb Q}A_1$ and a rational $u\ge0$ such that $(X,\Delta+uF)$ is log canonical near $x$ and its minimal center at $x$ is properly contained in $W$. Moreover,
\begin{equation}\label{eq:flatness_lc_cut}
 u\le (b_x(\Delta)-b_x(\Delta+uF)+\epsilon)
       (\frac{\operatorname{mult}_x W}{A_1^d\cdot W})^{1/d},
 \qquad d:=\dim W .
\end{equation}
\end{lemma}
\begin{proof}
Log canonicity gives $b_x(\Delta)\ge0$. Let $Z_d$ be the union of the $d$-dimensional centers through $x$. If $W$ is such a center, then
\[
 1\le\operatorname{mult}_x Z_d\le\binom{n-\lceil b_x(\Delta)\rceil}{n-d}.
\]
The first inequality holds because the nonempty germ $(Z_d,x)$ has positive integral multiplicity. The second is the multiplicity bound of Ghidelli and Lacini~\cite[Theorem~3.4]{gl24}. The binomial coefficient can be positive only if $b_x(\Delta)\le d$. For the initial pair, the exceptional divisor of the blowup at $x$ has log discrepancy $n$ and order one on $\mathfrak m_x$. On a curve the point divisor itself gives the same bound. Adding an effective divisor can only decrease each numerator in the formula for $b_x$ in Definition~\ref{def:flatness_local_discrepancy}.

Apply Ghidelli and Lacini's cutting proposition with both marked sets equal to $\{x\}$ and ample class $A_1$ \cite[Proposition 3.2 and Remark 3.3]{gl24}. Its nonempty surviving set must again be $\{x\}$, and it supplies $F,u$ and the smaller center at that point. Its discrepancy estimate reads
\[
 b_x(\Delta+uF)\le b_x(\Delta)
      -u(A_1^d\cdot W/\operatorname{mult}_x W)^{1/d}+\epsilon.
\]
Both the degree and the multiplicity are positive, so rearranging gives Eq.~\eqref{eq:flatness_lc_cut}. The cited remark supplies the initial case.
\end{proof}

\subsection{Multiplicity inside a smooth containing variety}\label{subsec:flatness_center_multiplicity}

A smooth variety containing the center gives a bound on the multiplicity term in the cost of a cut.

\begin{lemma}\label{lem:flatness_center_multiplicity}
Let $W$ be a positive-dimensional minimal log canonical center at $x$ on a smooth complex variety. Suppose its germ lies in a variety $W_0$ smooth at $x$ of dimension $D$. With $d:=\dim W$, one has
\[
 \operatorname{mult}_x W\le\binom{D-1}{d-1}.
\]
\end{lemma}
\begin{proof}
In a log canonical neighborhood, the centers are among the images of strata on a log resolution and are finite in number. Remove all proper centers inside $W$ that avoid $x$ and take an affine neighborhood of $x$ in what remains. Minimality at $x$ ensures that $W$ is a minimal center on this neighborhood. Local subadjunction gives $W$ rational singularities there \cite[Theorem 7.2]{fg12}. The surjection $\mathcal O_{W_0,x}\to\mathcal O_{W,x}$ induces a surjection on cotangent spaces, so the embedding dimension $v:=\dim_{\mathbb C}\mathfrak m_{W,x}/\mathfrak m_{W,x}^2$ is at most $D$. The Hilbert--Samuel multiplicity of a $d$-dimensional complex rational singularity is at most $\binom{v-1}{d-1}$ \cite[Theorem 3.1]{hw15}. This proves the bound.
\end{proof}

\subsection{Changing the marked point and isolating the final center}\label{subsec:flatness_moving_the_marked_point}

Between cuts we may need a smooth marked point on the current center. At the last cut we need an isolated point.

\begin{lemma}\label{lem:flatness_cut_relocation}
Let $X$ be a smooth complex projective variety, $U\subset X$ a nonempty open set, and $A_1$ an ample rational divisor. Suppose every positive-dimensional irreducible closed $W$ meeting $U$ satisfies
\[
 A_1^d\cdot W\ge d!r_d^{-d},\qquad d=\dim W,
\]
with $r_d>0$. In a sequence of cuts as in Lemma~\ref{lem:flatness_single_cut}, a positive-dimensional minimal center through a marked point in $U$ admits a smooth point of $U$ at which it remains minimal for the same boundary. If the terminal center is a point and the accumulated coefficient is below $T_0$, there is an effective $\Delta\sim_{\mathbb Q}sA_1$ with $s<T_0$ for which that point is isolated in the non-klt locus and the pair is log canonical near it.
\end{lemma}
\begin{proof}
Work in the log canonical neighborhood of the previous marked point. Every center not containing the current minimal center $W$ cuts out a proper closed subset of $W$. Avoid these finitely many subsets and the singular locus of $W$ in the nonempty open set $U\cap W$. At the chosen point $W$ is again minimal. At the final singleton apply tie breaking~\cite[Lemma~2.8]{gl24}. If the boundary is $\Delta_0\sim_{\mathbb Q}s_0A_1$, there is a fixed rational $a>0$ and, for sufficiently small rational $\eta>0$, an effective $E\sim_{\mathbb Q}aA_1$ such that $(1-\eta)\Delta_0+\eta E$ is log canonical at the point and has it as its unique center there. Choose $\eta$ so that $(1-\eta)s_0+\eta a<T_0$. The other finitely many centers avoid the point, which is therefore isolated in the non-klt locus.
\end{proof}

\subsection{Multiplicity and local discrepancy}\label{subsec:flatness_multiplicity_discrepancy}

We use an entropy function to express how the multiplicity bound depends on discrepancy and codimension.

\begin{definition}\label{def:flatness_entropy}
For $a,c\ge0$ set $h(a,c):=(a+c)\log(a+c)-a\log a-c\log c$, with $0\log0:=0$.
\end{definition}

Keeping the local discrepancy in the estimate improves the bound when the center has large discrepancy relative to its dimension.

\begin{lemma}\label{lem:flatness_discrepancy_multiplicity}
Let $W$ be a source center of dimension $d>0$ for Eq.~\eqref{eq:flatness_lc_cut}, with discrepancy $b:=b_x(\Delta)$. Suppose that $W$ lies in a variety smooth at $x$ of dimension $D$. Then
\[
 (\operatorname{mult}_x W)^{1/d}\le
 \exp h((1-b/d)/2,D/d-1).
\]
\end{lemma}
\begin{proof}
Write $v:=\dim_{\mathbb C}\mathfrak m_{W,x}/\mathfrak m_{W,x}^2$. The surjection on cotangent spaces from the smooth containing variety gives $v\le D$. Han's multiplicity estimate bounds $\log\operatorname{mult}_x W$ by $h((d-b)/2,v-d)$ \cite[Theorem~1.4]{han26}. The function $h$ is nondecreasing in each argument and homogeneous of degree one. Dividing by $d$ gives the claim. For the initial source $W=X$ the inequality holds directly, since $\operatorname{mult}_x X=1$.
\end{proof}

\subsection{A threshold for changing the marked point}\label{subsec:flatness_relocation_threshold}

The following curve specifies when to move the marked point to a smooth point of the current center.

\begin{definition}\label{def:flatness_reset_curve}
Set $C:=4771533/1000000$. For $0<y\le1$ let $v:=y^{1/3}$ and define
\[
 \begin{split}
 \omega(v)&:=\sum_{j=0}^{9}a_jv^j,
 \qquad a_j:=10^{-12}N_j,\\
 (N_0,N_1,N_2)&:=(501891555105,-7578444763,194228620962),\\
 (N_3,N_4,N_5)&:=(1639048836145,-4016007347227,5797515217434),\\
 (N_6,N_7)&:=(-5220694098142,2903599315402),\\
 (N_8,N_9)&:=(-919592898910,127589243994),\\
 Z(y)&:=y^{-2}\omega(v)^2,\qquad
 B(v):=-y Z'(y)/Z(y)=2-2v\omega'(v)/(3\omega(v)).
 \end{split}
\]
Set $Z(0):=+\infty$. For $0<s\le1$ let $G(s):=Z(y)$, where $s=y/Z(y)$.
\end{definition}

Along this curve, the logarithmic derivative of $G$ controls the entropy factor in the cost of a cut.

\begin{lemma}\label{lem:flatness_entropy_cost}
The function $G$ is well defined, decreases, and satisfies $G(1)=1$. For $0<s\le1$ and $z=G(s)$,
\[
 \mathrm e z\exp h((1-sz)/2,z-1)\le -C G'(s)/G(s).
\]
\end{lemma}
\begin{proof}
For a polynomial $q(v)=\sum_{j=0}^m q_jv^j$, the binomial theorem gives the Bernstein expansion on $[0,1]$,
\[
 b_k=\sum_{j=0}^k q_j\binom{k}{j}/\binom{m}{j},
 \qquad
 q(v)=\sum_{k=0}^m b_k\binom{m}{k}v^k(1-v)^{m-k}.
\]
The weights in this expansion are nonnegative and sum to one. Substitution of the displayed integers gives $\min_k b_k>0.501$ for $q=\omega$ and $\min_k b_k>0.388$ for $q=\omega''$. Also $\omega(1)=1$, $\omega(0)<1$, and $\omega'(1)<1.015$. Consequently $B(v)>11/20$, and convexity gives $\omega(v)\le1$. Thus $Z$ decreases, $Z(1)=1$, and $y/Z(y)$ increases continuously from zero to one. For $0<s<1$ we have
\[
 -sG'(s)/G(s)=B(v)/(1+B(v)),\qquad v=(sG(s))^{1/3}.
\]

Indeed, $s=y/Z(y)$ gives $\d\log s/\d\log y=1+B(v)$, while $G(s)=Z(y)$ gives $\d\log G/\d\log y=-B(v)$. Dividing gives the first identity, and $sG(s)=y=v^3$ gives the second. With $y=sG(s)$, the differential identity reduces the desired inequality to
\begin{equation}\label{eq:flatness_scalar_constant}
 \mathrm e(1+1/B(v))y\exp h((1-y)/2,Z(y)-1)<C .
\end{equation}

We give a finite interval certificate. Define
\[
 \begin{split}
 p(v)&:=\sum_{j=0}^8 v^j(\sum_{k=0}^j a_k-\mathbf1_{j\ge3}),\\
 R(v)&:=2p(v)(\omega(v)+v^3)/(1+v+v^2),\qquad
 \psi(t):=\log(1+t)/t,\quad \psi(0):=1 .
 \end{split}
\]
The identity $(1-v)p(v)=\omega(v)-v^3$ gives $R=2y^2(Z(y)-1)/(1-y)$ away from $v=1$, and the displayed polynomial quotient defines its continuous extension there. The logarithm of the left side of Eq.~\eqref{eq:flatness_scalar_constant} divided by $C$ is
\begin{equation}\label{eq:flatness_certificate_log_ratio}
 F(v)=1+\log((1+1/B)/C)+y\log y+
 \frac{1-y}{2}(\log(R+y^2)+\psi(y^2/R)).
\end{equation}
To obtain this formula, let $a=(1-y)/2$ and $c=Z(y)-1$. Expanding $h(a,c)=a\log(1+c/a)+c\log(1+a/c)$ and substituting $c/a=R/y^2$ gives $c\log(1+a/c)=a\psi(y^2/R)$. The remaining logarithms combine as $\log y+a\log(1+R/y^2)=y\log y+a\log(R+y^2)$. Thus $F$ extends continuously to both endpoints, with $0\log0:=0$. On the interior,
\begin{equation}\label{eq:flatness_certificate_derivatives}
 \begin{aligned}[b]
 vF'(v)&=3-\frac{vB'}{B(1+B)}-\frac32v^3\log(1+R/v^6)
                   -\frac{3B\omega^2}{R}\psi(v^6/R),\\
 B'&=-\frac23((\omega'+v\omega'')/\omega-v(\omega'/\omega)^2).
 \end{aligned}
\end{equation}

For the first identity, differentiate $F=1+\log((1+1/B)/C)+\log y+h(a,c)$ with respect to $\log v$. The last two terms in $vF'$ come from $v a'=-3y/2$ and $v c'=-3BZ(y)$, using $h_a=\log(1+c/a)$ and $h_c=(y^2/R)\psi(y^2/R)$. The second identity follows by the quotient rule applied to $B=2-2v\omega'/(3\omega)$.

Start with the eight successive subintervals of length $1/8$ in $[0,1]$. For a subinterval $I\subseteq[0,1/8]$, use Eq.~\eqref{eq:flatness_certificate_log_ratio} to bound $F(I)$ from above, taking the upper bound of $y\log y$ at the two endpoints by convexity. For every other $I$ with midpoint $m$, bound $F'(I)$ using Eq.~\eqref{eq:flatness_certificate_derivatives} and use the upper endpoint of
\[
 F(m)+(I-m)F'(I).
\]
Accept $I$ if the upper bound is negative. Otherwise bisect it and apply the same test to each half. Also bisect if a denominator interval is not strictly positive or a logarithm interval is outside its domain.
This bounds $F$ on $I$ by the mean value theorem. The following details specify the arithmetic. Enclose each input and arithmetic operation by rounding the endpoints outward to multiples of $2^{-96}$. Evaluate $\omega$, its two derivatives and $p$ in descending powers by Horner's rule. Positive integer powers of nonnegative intervals are evaluated at the two endpoints. For a signed interval $J=\omega'/\omega$, use the product $J\cdot J$ to enclose $J^2$. Compute $B$, $B'$, $R$, and $F'$ in this order, using the formulas for $B'$ and $vF'(v)$ in Eq.~\eqref{eq:flatness_certificate_derivatives}. The decreasing function $\psi(t)=\int_0^1(1+st)^{-1}\d s$ is bounded by evaluating its endpoint values in reverse order. At a positive endpoint $t$, intersect the quotient enclosure for $\log(1+t)/t$ with $[1/(1+t),1]$ using this integral representation.

To bound an endpoint logarithm, write $x=2^kz$ with $1\le z<2$. Use $\log x=k\log 2+\log z$. For $1\le z\le2$ let $q:=(z-1)/(z+1)$ and use
\[
 2q\sum_{j=0}^{19}\frac{(q^2)^j}{2j+1}
 \ \le\ \log z\ \le\
 2q\sum_{j=0}^{19}\frac{(q^2)^j}{2j+1}
       +\frac{2q^{41}}{41(1-q^2)} .
\]
The lower bound truncates the series $\log z=2\sum_{j\ge0}q^{2j+1}/(2j+1)$, whose terms are nonnegative. For the upper bound, use $1/(2j+1)\le1/41$ for $j\ge20$ and sum the remaining geometric series. Use the same bounds at $z=2$ for $\log2$, and evaluate the finite sum by Horner's rule. For the eight initial intervals the numbers of accepted subintervals, maximum depths below $[0,1]$ and ceilings of $10^{12}$ times the largest certified upper bound are, respectively,
\[
 \begin{array}{c|r|r|r}
 \text{Interval}&\text{Number}&\text{Depth}&\text{Upper bound} \\ \hline
 1&901&22&-8\\
 2&145&11&-286553\\
 3&1456&15&-56\\
 4&2736&15&-64\\
 5&5791&16&-5\\
 6&5320&16&-6\\
 7&8192&16&-9873\\
 8&8192&16&-4271
 \end{array}
\]
Every subinterval is accepted, proving Eq.~\eqref{eq:flatness_scalar_constant}.
\end{proof}

\subsection{A potential for the remaining dimension}\label{subsec:flatness_dimension_potential}

We integrate the cost bound to obtain a potential for successive cuts at one point.

\begin{definition}\label{def:flatness_group_potential}
For $d\ge1$ define $\rho_d:=d/(\mathrm e(d!)^{1/d})$. For $39\le q\le4096$ define
\[
 w(q):=\max\{q/(q+4.8),
             \rho_{\lceil q\rceil}\sqrt{q/\lceil q\rceil}\}.
\]
For $q>4096$ set $w(q):=q/(q+4.8)$. Define
\[
 P(q):=\log(2563/3)-\int_q^{4096}w(z)\frac{\d z}{z}\qquad(q\ge39).
\]
Then $P$ increases, $P(q)\le\log(1+q/4.8)$, and equality holds for $q\ge4096$.
\end{definition}

For successive cuts at one point, we compare the potential at the two endpoint levels.

\begin{lemma}\label{lem:flatness_weighted_group}
Consider cuts at the same point $x$ beginning in a center of dimension $D$ smooth at $x$. Normalize costs by $r_*:=\max_d r_d$ and omit the $\epsilon$ terms of Eq.~\eqref{eq:flatness_lc_cut}. For a source $W$ of dimension $d\ge1$, let
\[
 F_W:=r_*^{-1}(\operatorname{mult}_xW/(A_1^d\cdot W))^{1/d}.
\]
Write $s=u/D$ for the normalized discrepancy within a cut and $q=D/G(s)$. Suppose that each source of dimension $d\ge2$ satisfies $D/d\le Z(b/d)$ at its starting discrepancy $b$. On any portion with $q\ge39$, its normalized cost between $q_1$ and $q_2\le q_1$ is at most $C(P(q_1)-P(q_2))$.
\end{lemma}
\begin{proof}
Using the Bernstein coefficients as in Lemma~\ref{lem:flatness_entropy_cost}, the smallest coefficients of $1+v^3-2\omega(v)^2$ and $3\omega(v)-2v\omega'(v)$ are $0$ and $0.971674745028$, respectively. Thus $Z(y)\le(1+y)/(2y^2)$ and $B(v)\ge1$. Fix $s$ and write $y=sz$. For $1<z\le G(s)$ we have $z\le Z(y)$ because $Z$ decreases and $G(s)=Z(sG(s))$. The derivative of $\log(z\exp h((1-y)/2,z-1))$ with respect to $\log z$ is
\[
 1-(y/2)\log(1+2(z-1)/(1-y))+z\log(1+(1-y)/(2(z-1))).
\]
The two logarithms come from the partial derivatives $h_a=\log(1+c/a)$ and $h_c=\log(1+a/c)$, with $a=(1-y)/2$ and $c=z-1$. At fixed $s$, their coefficients are $\d a/\d\log z=-y/2$ and $\d c/\d\log z=z$. Hence
\begin{equation}\label{eq:flatness_entropy_log_slope}
 \frac{\d\log(z\exp h((1-y)/2,z-1))}{\d\log z}
 \ge 1-y\log(1+1/y)+\frac{z(1-y)}{2z-1-y}
 \ge 1-\log2+\tfrac14>\tfrac12.
\end{equation}
For the first inequality, $z\le(1+y)/(2y^2)$ gives $1+2(z-1)/(1-y)\le(1+1/y)^2$ in the negative term, and $\log(1+t)\ge t/(1+t)$ bounds the positive term from below. For the second, $y\log(1+1/y)$ increases to $\log2$, while the fraction decreases in $z$ and equals $1/(2(1+y))\ge1/4$ at $z=(1+y)/(2y^2)$. The last inequality uses $\log2<3/4$.

Set $J(s):=-CG'(s)/G(s)$. At a source of dimension $d\ge2$, let $z:=D/d$. The source condition gives $z\le G(s)$ for $0<s\le b/D$. Let $\Phi_s(z):=\mathrm e z\exp h((1-sz)/2,z-1)$. Then
\[
 DF_W\le J(s)\rho_d\min\{1,\sqrt{q/d}\}.
\]
The degree bound and Lemma~\ref{lem:flatness_discrepancy_multiplicity} give $DF_W\le\rho_d\Phi_s(z)$, since $Ds\le b$ and $h$ increases in its first argument. Integrating Eq.~\eqref{eq:flatness_entropy_log_slope} from $z$ to $G(s)$ gives $\Phi_s(z)/\Phi_s(G(s))\le\sqrt{z/G(s)}=\sqrt{q/d}\le1$, with the endpoint $z=1$ obtained by continuity. Lemma~\ref{lem:flatness_entropy_cost} gives $\Phi_s(G(s))\le J(s)$. The sequence $\rho_d/\sqrt d$ decreases. Indeed $(d!)^{1/d}\le(d+1)/2$ by arithmetic--geometric mean, and $(d/(d+1))^{(d+1)/2}$ increases from $1/2$ for $d\ge1$, as follows by differentiation. These inequalities yield $(d!)^{1/d}\le(d+1)(d/(d+1))^{(d+1)/2}$, which gives the claimed decrease. Maximizing the bound over integers $d\ge q$ therefore gives the ceiling term of $w$. For $d\ge4096$, Stirling's lower bound gives $\mathrm e(d!)^{1/d}\ge d+\frac12\log(2\pi d)\ge d+4.8$. The ceiling term is then at most $q/(q+4.8)$ for $q\ge4096$, since $\sqrt q/(q+4.8)$ decreases for $q\ge4.8$.

For $d=1$, Lemma~\ref{lem:flatness_center_multiplicity} gives $F_W\le1$, while $Ds\le1$. By Lemma~\ref{lem:flatness_entropy_cost}, $sJ(s)=CB/(1+B)\ge C/2$. Thus $DF_W/J(s)\le2/C<39/(39+4.8)\le w(q)$ for $q\ge39$. Consecutive discrepancy intervals at the same point have disjoint interiors. Integrate $DF_W\le J(s)w(q)$ on them and use $J(s)\d s=C\d q/q$.
\end{proof}

\subsection{A multiplicity bound for the remaining cuts}\label{subsec:flatness_remaining_cuts}

For the final cuts, the Hilbert function of the center gives a family of bounds on its multiplicity.

\begin{lemma}\label{lem:flatness_terminal_moment}
Let $W$ be a source of dimension $d>0$ and discrepancy $b$ for Eq.~\eqref{eq:flatness_lc_cut}. Suppose $W$ lies in a variety of dimension $D$ smooth at the marked point. Let $m:=\operatorname{mult}_x W$ and $c:=D-d$. For $0\le u\le b$ and every integer $k\ge0$,
\begin{equation}\label{eq:flatness_moment_cap}
 (k+1-(d-u)/2)m\le\binom{c+k+1}{k}.
\end{equation}
\end{lemma}
\begin{proof}
The Hilbert function of an Artinian reduction satisfies $\sum_j h_j=m$, $\sum_j jh_j\le(d-b)m/2$ and $h_j\le\binom{c+j-1}{j}$, with $h_0=1$. For $c>0$, multiply $h_j$ by $(k+1-j)$ and sum. The terms for $j>k$ are nonpositive, and $\sum_{j=0}^k(k+1-j)\binom{c+j-1}{j}=\binom{c+k+1}{k}$ by two applications of the binomial summation identity. This gives Eq.~\eqref{eq:flatness_moment_cap} since $u\le b$ \cite[Appendix A, Eq.~(13) and Corollary~A.2]{han26}. If $c=0$ the source is smooth and the bound holds with $m=1$.
\end{proof}

\subsection{Finite-dimensional bounds for changing the marked point}\label{subsec:flatness_finite_dimensional_bounds}

In bounded dimension we can track the remaining cutting cost by a finite recurrence.

\begin{lemma}\label{lem:flatness_small_cut_cost}
For every smooth start in dimension $1\le D\le360$, one can finish with normalized cost at most $S_D$ as defined below, excluding the $\epsilon$ terms.
\end{lemma}
\begin{proof}

For $1\le D\le16$, keep the dependence on the starting discrepancy of each individual cut. For $1\le d\le D$ and $1\le m\le\binom{D-1}{d-1}$ set $c=D-d$ and define
\[
 \beta_{d,m}:=\min\{d,\min_{k\ge0}(d-2(k+1)+2\tbinom{c+k+1}{k}/m)\}.
\]
Each constraint follows by rearranging Eq.~\eqref{eq:flatness_moment_cap}. When $k+1\le(d-b)/2$ it holds directly. For a smooth initial source use $m=1$. For $c>0$ the first difference of the expression in $k$ is $2\binom{c+k+1}{k+1}/m-2$. Thus its minimum occurs at the first $k$ with $\binom{c+k+1}{k+1}\ge m$. For $c=0$ we have $m=1$ and may take $k=0$. Round each $\beta_{d,m}$ upwards to a multiple of $10^{-6}$, discarding nonpositive values. Round $(m/d!)^{1/d}$ upwards to a multiple of $10^{-8}$. For fixed $d$, let $f_d(b)$ be the largest rounded rate among the entries whose rounded $\beta_{d,m}$ is at least $b$.

Let $E$ consist of $0,D$ and the positive rounded endpoints for all $1\le d\le D$. For a fixed sequence of source dimensions and multiplicities, the cost is linear in its weakly decreasing discrepancies, each subject to its endpoint bound. At a vertex of this polytope, every maximal block of equal discrepancies meets an endpoint constraint or zero, since otherwise every entry of the block can be perturbed together in both directions. Thus some maximum uses only $E$. The first discrepancy may be increased to $D$ because the first center is smooth. Starting from $V_0(0)=0$, set $V_d(0)=0$ and, for $b\in E$ with $0<b\le d$, define
\[
 V_d(b)=\max_{b'\in E,\ 0\le b'\le\min(b,d-1)}
           \{(b-b')f_d(b)+V_{d-1}(b')\}.
\]
At $d=1$ the only successor is zero. Skipped dimensions are permitted by the term $b'=b$ whenever $b\le d-1$. Taking $S_D=V_D(D)$ bounds the maximum cost, including all roundings.

For $D\ge17$ we use rounded discrepancy states. A source of dimension $d$ starting at discrepancy at least $i/h$, with $0\le i<hd$, has multiplicity at most $m_{d,i}=1$ if $d=D$. Otherwise let $c:=D-d$, $a:=(d-i/h)/2$, $k:=\lfloor(c+1)a/c\rfloor$, and let $m_{d,i}$ be the minimum of
\[
 \binom{D-1}{d-1},\qquad \binom{D-\lceil i/h\rceil}{c},\qquad
 \lfloor\binom{c+k+1}{k}/(k+1-a)\rfloor.
\]
The first bound is Lemma~\ref{lem:flatness_center_multiplicity}. The second is \cite[Remark~A.3]{han26}, using that the binomial increases with the embedding codimension. For the last apply Eq.~\eqref{eq:flatness_moment_cap} at $u=i/h$ and note that $k+1>a$. Set $V:=10^6$ and $f_d(j):=\lceil V(m_{d,j-1}/d!)^{1/d}\rceil$ for $1\le j\le hd$.

For $17\le D\le24$ and $h=32$ form a fixed-point bound $E_D$ using $A_0(0)=A_d(0)=0$ and
\[
 A_d(j)=\max_{0\le k\le\min(j,h(d-1))}\{(j-k)f_d(j)+A_{d-1}(k)\},\qquad E_D=A_D(hD)/(hV).
\]
For a uniform $U\in[0,1)$ round every discrepancy $b$ to $J(b)=\lfloor hb+U\rfloor$. The rounded endpoints preserve order and $\mathbb E[J(b)]=hb$. If $j=J(b)>0$ is the starting node of a cut, then $b\ge(j-1)/h$ and $f_d(j)/V$ bounds its rate. The expected rounded length of each cut from $b$ to $b'$ is $h(b-b')$. Taking expectations of the rounded path cost proves the bound. The initial source is smooth and its rate bound is constant, so extending its initial discrepancy to $D$ is allowed.

Now take $h=4$. Begin with $A'_0(0)=0$. Having computed $A'_{d-1}$, form $W_d(0)=0$ and
\begin{equation}\label{eq:flatness_rounded_continuation}
 W_d(j)=\max_{0\le k\le\min(j,h(d-1))}\{(j-k)f_d(j)+A'_{d-1}(k)\}\qquad(1\le j\le hd).
\end{equation}
For $d=D$ use $A'_D=W_D$. For $d<D$ define $L_d:=hV\max_{1\le e\le d}S_e$, rounding the previously computed $S_e$ upwards to a multiple of $1/(hV)$. Set $A'_d(j)=L_d$ if $W_d(i)\ge L_d$ at every node $0\le i\le hd$ with $|i-j|\le1$. At all other nodes set $A'_d(j)=W_d(j)$.

We claim that $A'_d$ interpolated linearly at $hb$ bounds, in units $1/(hV)$, the cost from any source of dimension at most $d$ and discrepancy $b$. First consider continuing from a source of dimension $d$ to discrepancy $b'$. With the same uniform offset $U$ round $hb$ and $hb'$ to $j=\lfloor hb+U\rfloor$ and $k=\lfloor hb'+U\rfloor$. Their expected difference is $h(b-b')$. If $j>0$, the rate $f_d(j)/V$ is at least the actual rate, and if $j=0$ the rounded length is zero. By induction the remaining cost is bounded by the interpolation of $A'_{d-1}$ at $hb'$, which is exactly $\mathbb E[A'_{d-1}(k)]$. Taking expectations in Eq.~\eqref{eq:flatness_rounded_continuation} proves the asserted continuation bound with the interpolation of $W_d$. A source of smaller dimension may skip this stage via $k=j$. The expectations only evaluate interpolants of the two deterministic endpoint discrepancies of the current cut.

For an actual source of dimension $e\le d<D$, the bound $L_d$ is also available. Retain the boundary and move to a smooth point where that center remains minimal as in Lemma~\ref{lem:flatness_cut_relocation}, then use the previously proved budget for $e$. On a grid cell where one raw endpoint is below $L_d$, both endpoint values of $W_d$ are retained, so the interpolation bounds the continuation. On every other cell both adjusted endpoints are at least $L_d$ and the interpolation bounds the cost of changing the point. This proves the claim without accumulating a rounding error for each cut. At zero discrepancy the point may be retained and all subsequent discrepancy costs are zero. At the initial smooth source its rate is constant, and starting the first interval at $D$ only increases its upper bound.

For $17\le D\le24$ take $S_D=\min\{A'_D(4D),\lceil4V E_D\rceil\}/(4V)$ and for $25\le D\le360$ take $S_D=A'_D(4D)/(4V)$.
\end{proof}

\subsection{Changing the marked point during the final cuts}\label{subsec:flatness_final_cuts}

The finite recurrence bounds the cost that remains when the potential estimate stops.

\begin{lemma}\label{lem:flatness_terminal_offset}
Under the degree hypotheses of Lemma~\ref{lem:flatness_cut_relocation}, normalize costs by $r_*:=\max_d r_d$. Every smooth start of dimension $D\ge39$ has normalized budget $CP(D)-0.65689$, excluding perturbation terms. For $5\le D\le38$ a valid normalized budget is $\bar S_D$ computed below. In every dimension $D\ge5$ the resulting normalized budget is less than $C\log(1+D/B_*)$.
\end{lemma}
\begin{proof}
Let $S_d$ be the finite smooth-start budgets of Lemma~\ref{lem:flatness_small_cut_cost} and set $V=10^6$. For $d\le16$, define $U_d:=\lceil4V S_d\rceil$. Inductively, for $17\le D\le360$ repeat that lemma's rounded discrepancy recurrence using $h_D=32$ for $D\le120$ and $h_D=8$ otherwise. Use the same integer rates $f_d(j)=\lceil V(m_{d,j-1}/d!)^{1/d}\rceil$ at this mesh. The cap for each intermediate layer $d<D$ is $(h_D/4)\max_{1\le e\le d}U_e$, using the same neighboring-node criterion. Write $W_D$ for the unmodified final layer and define
\[
 U_D:=\min\{\lceil4V S_D\rceil,\lceil4W_D(h_D D)/h_D\rceil\},\qquad \bar S_D:=U_D/(4V).
\]
Also write $\bar S_d=U_d/(4V)$ for $d\le16$. The common-offset interpolation and the option of changing the point prove inductively that every $\bar S_D$ is a valid budget.

For $D\ge361$ begin at a smooth point of the minimal center in $U$, chosen as in Lemma~\ref{lem:flatness_cut_relocation}. Retain this point while making the cuts of Lemma~\ref{lem:flatness_single_cut} and write $q=D/G(u/D)$ at discrepancy $u>0$. The initial level is at most $D$, and $q$ decreases to zero with $u$. Above level $39$, after each completed cut with new center of dimension $e\ge2$ and discrepancy $b'$, change the point if $D/e\ge Z(b'/e)$. Since $Z$ is decreasing and $G(s)=Z(sG(s))$, at a change of point $D/e\ge G(b'/D)$ and hence $e\le q$. Otherwise the next source satisfies the source condition of Lemma~\ref{lem:flatness_weighted_group}. The initial source satisfies it since $Z\ge1$, and that lemma also treats sources of dimension one. If $q$ is the level reached at the first change of point or the first crossing of level $39$, then
\begin{equation}\label{eq:flatness_cost_to_level}
 \text{normalized cost down to level }q\le C(P(D)-P(q)).
\end{equation}

Indeed, if the initial level is $q_1$, Lemma~\ref{lem:flatness_weighted_group} bounds the cost by $C(P(q_1)-P(q))$. Since $q_1\le D$ and $P$ increases, $P(q_1)\le P(D)$.

For the remaining cuts let $t:=u\sqrt D$. Take $[L,H]$ containing $\sqrt D$ from the partition with endpoints $19,21,24,29,36,45,\infty$. Set $h=16$ and $V=10^6$. For $q_0=39$ define $a(z):=\max\{\omega(0),\omega(z)\}$, $v_0:=(q_0/L^2)^{1/6}$ and $v_{j+1}:=(a(v_j)^2 q_0/L^2)^{1/6}$ for $0\le j<4$. Round each sixth root, each evaluation of $a$, and $\sqrt{q_0}$ upwards to a multiple of $10^{-6}$, and set $N=\lceil h a(v_4)q_0\sqrt{q_0}\rceil$. Indeed, for $v=((u/D)G(u/D))^{1/3}$ one has $v^3=\omega(v)\sqrt{q/D}$ and $t=\omega(v)q^{3/2}$. Convexity of $\omega$ gives $a(z)=\max_{0\le y\le z}\omega(y)$. Since $\omega\le1$ and $D\ge L^2$, successive substitution gives $v\le v_j$ for each $j$ whenever $q\le q_0$. Thus $N\ge ht$.

The rate $F_W/\sqrt D$ for $d=1$ is at most $1/L$. For all $d\ge39$ it is at most $g_{39}=\sqrt{2\mathrm e/39}/(39!)^{1/39}$ by Lemma~\ref{lem:flatness_discrepancy_multiplicity}. Indeed, for $z=D/d>1$ we have $\exp h(1/2,z-1)=\sqrt{2z-1}(1+1/(2(z-1)))^{z-1}\le\sqrt{2\mathrm e z}$, also at $z=1$ by continuity. Thus $F_W/\sqrt D\le\sqrt{2\mathrm e/d}/(d!)^{1/d}\le g_{39}$. For $2\le d<39$ apply Eq.~\eqref{eq:flatness_moment_cap} for $0\le k\le\lfloor d/2\rfloor$. Write $b=d-2k-2$ and
\[
 B_{d,k}=\frac{2}{d!k!}\prod_{i=0}^{k-1}(1-(d-k-1+i)/H^2),
\]
with product one when $H=\infty$. For $b=-2$ use the bound $B_{d,k}/(2+t/H)$, taking $t/H=0$ when $H=\infty$. For $b\ge-1$ use
\[
 \frac{B_{d,k}}{L^{b+1}(t-bJ)},\qquad
 J=\begin{cases}L& b\le0,\\H&b>0.\end{cases}
\]
Omit this choice if its denominator is nonpositive or if $b>0$ and $H=\infty$. Let $g_d(t)^d$ be the minimum of the available bounds. The moment estimate divided by $d!D^{d/2}$ gives the bound with $L,H,J$ all replaced by $\sqrt D$, since the binomial coefficient equals $D^k/k!$ times the product evaluated at $H=\sqrt D$. Using $H$ in the product increases its factors. For $b=-2$, $2+t/H\le2+t/\sqrt D$. For $b\ge-1$, $L^{b+1}\le(\sqrt D)^{b+1}$, and the choice of $J$ gives $t-bJ\le t-b\sqrt D$ for either sign of $b$. Thus every retained positive denominator is at most its value at $\sqrt D$. Thus $F_W/\sqrt D\le g_d(t)$. Each rate is nonincreasing in $t$.

Set $f_d(j)=\lceil V g_d((j-1)/h)\rceil$ and use $2.718281829$ for $\mathrm e$ in $g_{39}$. With $A_0(0)=0$, $W_d(0)=A_d(0)=0$, form
\begin{equation}\label{eq:flatness_terminal_recurrence}
 W_d(j)=\max_{0\le k\le j}\{(j-k)f_d(j)+A_{d-1}(k)\},\qquad 1\le j\le N.
\end{equation}
For $d=1$ only $k=0$ is allowed. For $d<39$ define $E_d:=hV\max_{1\le e\le d}\bar S_e$. Replace $W_d(j)$ by $E_d$ if all $W_d(i)$ at nodes $i$ with $0\le i\le N$ and $|i-j|\le1$ are at least $E_d$. Keep $W_d(j)$ otherwise. These values define $A_d(j)$. At the top layer use $A_{39}=W_{39}$.

To see why the replacement works, suppose the current source has dimension $e\le d<39$ and the remaining cut has not yet been chosen. At the same point the interpolant of $W_d$ bounds the cost of continuing, by the common-offset argument of Lemma~\ref{lem:flatness_small_cut_cost}, applied to $t=u\sqrt D$ with rates $F_W/\sqrt D$. A smaller source may skip any layer by taking $k=j$ in Eq.~\eqref{eq:flatness_terminal_recurrence}. Alternatively, change to a smooth point of its minimal center and invoke its finite bound $\bar S_e$. If a grid cell has a raw endpoint below $E_d$, both endpoints on the cell retain their raw values. On every other cell both adjusted endpoints are at least $E_d$, so changing the point suffices. This gives the assertion for the interpolant of $A_d$ by induction.

The threshold can be crossed inside an already chosen cut. For such a cut with source dimension $d\ge2$, the source condition in Lemma~\ref{lem:flatness_weighted_group} gives $d\ge q$ at the threshold, hence $d\ge39$. Charge the remaining portion and all subsequent portions in dimensions at least $39$ at the constant top rate. Only after reaching the next lower-dimensional source can a cap be used. If the crossing source has dimension one, its entire remaining cost is at most one, since its discrepancy is at most one and $F_W\le1$. If the initial level is already at most $39$, the initial smooth source itself has dimension $D\ge361$. These observations justify using the uncapped top interpolant even for a crossing inside a cut.

The recurrence in Eq.~\eqref{eq:flatness_terminal_recurrence} gives the following upper bounds $T$ for the terminal cost, in each case $T=\max_j W_{39}(j)/(hV)$.
\[
\begin{array}{c|r|c}
 {}[L,H]&N&T\\ \hline
 {}[19,21]&2648&9.7556864375\\
 {}[21,24]&2591&9.7253310625\\
 {}[24,29]&2523&9.6839070625\\
 {}[29,36]&2440&9.595857625\\
 {}[36,45]&2361&9.5025406875\\
 {}[45,\infty)&2293&9.578975375
\end{array}
\]
To lower bound $\log x$ for $x\ge1$, write $x=2^n y$ with $1\le y<2$. Use $nL(2)+L(y)$, where $L(z)=2\sum_{j=0}^{23}((z-1)/(z+1))^{2j+1}/(2j+1)$. On the mesh of step $1/256$ on $[39,4096]$, with left endpoint $x$ and $l=1+\lfloor x\rfloor$, round
\[
 \max\{1/(x+4.8),\rho'_l/\sqrt{xl}\}
\]
upwards to a multiple of $10^{-10}$. Here $\rho'_l$ is obtained by substituting $2.718281828$ for $\mathrm e$ in $\rho_l$ and rounding upwards to a multiple of $10^{-8}$. Both integrands decrease inside each mesh cell. Subtracting this upper sum from the lower bound on $\log(1+4096/4.8)$ gives $P_-(q)\le P(q)$ at the indicated mesh points. Every rounded root can be checked by integer powers. The resulting margins satisfy
\[
 \begin{aligned}
 CP_-(39)-\max T&>0.6569000,\\
 CP_-(39)-\max_{1\le e<39}\bar S_e&>0.7599726,\\
 \min_{39\le e\le360}(CP_-(e)-\bar S_e)&>0.6608866.
 \end{aligned}
\]
All of these tests use integer powers and rational comparisons. The last establishes the initial range of the induction. In higher dimension a reset at level $q>39$ to dimension $e\ge39$ has $q\ge e$ and carries the discounted induction budget $CP(e)-0.65689$. For $e<39$ the middle comparison suffices. If level $39$ is reached first, the first comparison bounds the remaining cost by $CP(39)-0.65689$. If the initial level is already below $39$, the same terminal estimate suffices since $P(D)\ge P(39)$. Adding the cost bound in Eq.~\eqref{eq:flatness_cost_to_level} gives a total of at most $CP(D)-0.65689$. This completes the induction.

Since $P(D)\le\log(1+D/4.8)$, the normalized budget for $D\ge39$ is at most $C\log(1+D/4.8)-0.65689$. For $B=5.42$ the difference $C\log(1+D/4.8)-C\log(1+D/B)$ is at most $C\log(B/4.8)<0.65689$ by the logarithm estimates in this proof.

For the finite ranks needed below, direct substitution of the same $\bar S_j$ gives the following lower bounds for $C\log(1+j/5.42)-\bar S_j$.
\[
\begin{array}{c|rrrr}
 j & 5\le j\le9 & 10\le j\le16 & 17\le j\le24 & 25\le j\le38 \\ \hline
 \text{lower bound}&0.001648&0.042732&0.114789&0.186352
\end{array}
\]
Evaluate with $U_j=4V\bar S_j$ and the lower logarithm sum above. For an upper approximation, after reduction to $1\le y\le2$ add $2v^{49}/(49(1-v^2))$ to the truncated series, where $v=(y-1)/(y+1)$, including at $y=2$. The same bounds give $C\log(1+2/5.42)<3/2<C\log(1+2/5.41)$, so $5.41<B_*<5.42$. The finite-rank comparisons and the estimate for $D\ge39$ now give the stated budget.
\end{proof}

\subsection{Adjoint nonvanishing at an isolated point}\label{subsec:flatness_adjunction}

Once the cuts isolate a point, vanishing for the multiplier ideal produces an adjoint section.

\begin{lemma}\label{lem:flatness_isolated_nonvanishing}
Let $X$ be a smooth complex projective variety, $N$ an integral Cartier divisor, and $D$ an effective rational divisor such that $N-D$ is nef and big. If the non-klt locus of $(X,D)$ has an isolated closed point $x$, then $H^0(X,\mathcal O_X(K_X+N))\ne0$.
\end{lemma}
\begin{proof}
Let $\mathcal J:=\mathcal J(X,D)$ be the multiplier ideal, let $Z$ be the closed subscheme it defines, and let $H:=\mathcal O_X(K_X+N)$. The support of $Z$ is the non-klt locus. The part of $Z$ supported at $x$ is therefore an open and closed subscheme with a nonzero local Artinian coordinate ring. The restriction of the line bundle $H$ to it is free of rank one, so it admits a nonzero section. Extend that section by zero over the other components of $Z$. In the exact sequence
\[
 0\longrightarrow H\otimes\mathcal J\longrightarrow H\longrightarrow H|_Z\longrightarrow0,
\]
Nadel vanishing gives $H^1(X,H\otimes\mathcal J)=0$ because $N-D$ is nef and big \cite[Definition 2.4 and Theorem 2.5]{gl24}. Thus the restriction map on global sections is surjective and the section just constructed has a nonzero lift.
\end{proof}

\subsection{An interior lattice point in a rational polytope}\label{subsec:flatness_interior_lattice_point}

On the toric variety of a rational polytope, an adjoint section yields a lattice point satisfying every facet inequality strictly.

\begin{lemma}\label{prop:flatness_toric_interior}
Let $P$ be a full-dimensional rational polytope in a lattice of rank $n\ge5$. With $C,B_*$ as in the proof of Theorem~\ref{thm:general_subspace_flatness_formal}, if $C\log(1+n/B_*)R(M,P)<1$, then $\operatorname{int}P$ contains a lattice point.
\end{lemma}
\begin{proof}
Use the toric model $(X,L,T)$ of Definition~\ref{def:flatness_toric_model}. We apply toric adjunction as in \cite[Theorem 5.2(a)]{ai20}, using the degree bound in Lemma~\ref{lem:flatness_toric_degree} in every dimension. Since the big cone is open and $L$ is big, choose a sufficiently small positive rational multiple $A$ of an invariant ample divisor on $X$ so that $L-A$ is big. A positive integral multiple of $L-A$ has a section. The torus action on its space of sections gives a nonzero character eigensection. Its divisor of zeros is invariant and disjoint from $T$, where every character is invertible. Dividing by the multiple gives an effective invariant rational divisor $E$ with
\begin{equation}\label{eq:flatness_toric_decomposition}
 L\sim_{\mathbb Q} A+E,\qquad \operatorname{Supp} E\cap T=\varnothing .
\end{equation}
Choose $T_0$ strictly between $C\log(1+n/B_*)R(M,P)$ and $1$ and then a rational $\tau>0$ with $(1+\tau)T_0<1$. The divisor $A_1:=L+\tau A$ is ample. Mixed intersections of nef classes on any $d$-dimensional subvariety $W$ are nonnegative, as one sees by approximation by ample classes. Expanding $A_1^d\cdot W$ therefore gives $A_1^d\cdot W\ge L^d\cdot W$. Lemma~\ref{lem:flatness_toric_degree} supplies the degree hypotheses with $U:=T$ and $r_d:=R_d(P)$. Starting with zero boundary in dimension $n$, apply the cuts of Lemma~\ref{lem:flatness_terminal_offset}. Their total coefficient before perturbations is bounded by $C\log(1+n/B_*)r_*$, where $r_*=\max_d R_d(P)=R(M,P)$ by Lemma~\ref{lem:flatness_quotient_bounds}. Let $\gamma:=T_0-C\log(1+n/B_*)r_*>0$. Choose each $\epsilon$ in Eq.~\eqref{eq:flatness_lc_cut} small enough that its contribution is less than $\gamma/(2n)$. Each cut strictly decreases the center dimension, and changing the marked point preserves that dimension. Thus there are at most $n$ cuts, and the total coefficient before tie breaking is less than $T_0$. Apply Lemma~\ref{lem:flatness_cut_relocation} at the final point. This gives an effective $\Delta'\sim_{\mathbb Q}s'A_1$, $s'<T_0$, with an isolated non-klt point $x\in T$. Since $x\notin\operatorname{Supp} E$ by Eq.~\eqref{eq:flatness_toric_decomposition}, the divisor $\Delta:=\Delta'+s'\tau E$ agrees with $\Delta'$ near $x$. Its class satisfies
\[
 \Delta\sim_{\mathbb Q}s'(L+\tau A+\tau E)\sim_{\mathbb Q}sL,\qquad s:=(1+\tau)s'<1 .
\]

The first equivalence uses $\Delta'\sim_{\mathbb Q}s'A_1$ and $A_1=L+\tau A$. The second uses $A+E\sim_{\mathbb Q}L$ from Eq.~\eqref{eq:flatness_toric_decomposition}. Finally, $s'<T_0$ and $(1+\tau)T_0<1$ give $s<1$.

Set $N:=\lceil L\rceil$ by rounding its invariant coefficients and define $B:=N-L$. The smoothness of $X$ makes $N$ Cartier, and $B$ is effective and disjoint from $T$. Thus $x$ is still isolated in the non-klt locus for $D:=B+\Delta$, and $N-D\sim_{\mathbb Q}(1-s)L$ is nef and big. Lemma~\ref{lem:flatness_isolated_nonvanishing} gives a nonzero section of $K_X+N$. With $K_X:=-\sum_\rho D_\rho$, its space of sections has a character basis, so for some $u\in M$,
\[
 \langle u,v_\rho\rangle\ge 1-\lceil a_\rho\rceil\qquad\text{for every ray }\rho .
\]
For an integral pairing this is equivalent to $\langle u,v_\rho\rangle>-a_\rho$. The refinement contains all facet rays of the original normal fan. The strict inequalities for those rays put $u$ in $\operatorname{int}P$.
\end{proof}

\subsection{Rational approximation from inside a convex body}\label{subsec:flatness_inner_approximation}

To pass to a general convex body, we approximate it from inside while controlling every quotient volume.

\begin{lemma}\label{lem:flatness_inner_approximation}
Let $C\subset M_{\R}$ be a convex body, $z\in\operatorname{int}C$, and $0<\delta<1$. There is a full-dimensional polytope $P$ with vertices in $M\otimes_{\mathbb Z}\mathbb Q$ such that
\[
 z+(1-\delta)(C-z)\subseteq P\subseteq\operatorname{int} C,
 \qquad R_d(P)\le R_d(C)/(1-\delta)\quad(1\le d\le n).
\]
\end{lemma}
\begin{proof}
Take $z+\rho B\subset C$ with $\rho>0$. The contracted body $C_\delta:=z+(1-\delta)(C-z)$ satisfies $C_\delta+\delta\rho B\subset C$ by convexity. In lattice coordinates, choose a rational cubical mesh whose cells have diameter strictly less than $\delta\rho$. Only finitely many closed cells meet $C_\delta$, and every vertex of each such cell lies in $\operatorname{int} C$. The convex hull $P$ of those vertices lies there as well and contains the whole of $C_\delta$. In each rank-$d$ quotient, $\operatorname{vol}(qP)\ge(1-\delta)^d\operatorname{vol}(qC)$. Taking inverse $d$th roots and then the supremum over the quotients gives the stated estimate.
\end{proof}

\section{A Linear Bound for Classical Flatness with Optimal Constant}\label{sec:classical_flatness}

Sections~\ref{subsec:flatness_profile_envelope}--\ref{subsec:flatness_amplification} use projection volumes in each rank to characterize the leading logarithmic constant. Sections~\ref{subsec:flatness_lift_image} and~\ref{subsec:flatness_classical_width} treat linear images and classical lattice width. Sections~\ref{subsec:flatness_dyadic_cost}--\ref{subsubsec:flatness_haar_entropy} group the ranks into dyadic ranges to bound the covering radius and, in turn, reverse relative entropy on the torus.

\subsection{The concave envelope of the projection volumes}\label{subsec:flatness_profile_envelope}

We retain the dependence on the quotient rank by taking a concave envelope of the normalized projection data.

\begin{definition}\label{def:flatness_projection_profile}
Let $M$ be a lattice of rank $n\ge1$ and $K$ a convex body in $M_{\R}$. With $R_j(K)$ as in Definition~\ref{def:flatness_projection_bounds}, define $p_0(K):=1$ and $p_j(K):=R_j(K)^j/j!$ for $1\le j\le n$. Let $L_K$ be the least concave majorant of the points $(j,\log p_j(K))$ on $[0,n]$. Define
\[
 b_j(K)=\exp(L_K(j)-L_K(j-1)),\qquad S(K)=\sum_{j=1}^n b_j(K),\qquad h_n=\sum_{j=1}^n1/j.
\]
\end{definition}

We compare the exponentiated slopes with the harmonic sequence to bound their sum.

\begin{lemma}\label{lem:flatness_projection_envelope}
The numbers $b_j(K)$ are positive and nonincreasing, and $S(K)\le h_n R(M,K)$.
\end{lemma}
\begin{proof}
Concavity gives the monotonicity. The piecewise linear interpolation of $j\log R(M,K)-\log j!$ is concave and dominates the data, so it dominates $L_K$. Since $L_K(0)=0$, this gives $\sum_{i=1}^j\log b_i(K)\le\sum_{i=1}^j\log(R(M,K)/i)$ for each $j$. For decreasing sequences, the sum of $(x_i-t)_+$ is the maximum of the prefix sums of $x_i-t$, including the empty prefix. Apply this observation to the two sides and integrate against $e^t\d t$ on $\R$. The identity $\int_{-\infty}^x(x-t)e^t\d t=e^x$ gives the result.
\end{proof}

\subsection{Projection volumes of a sum of gauges}

To combine examples in different dimensions, we take a weighted sum of their gauges.

\begin{lemma}\label{lem:flatness_sum_of_gauges}
Let $M=\bigoplus_{i=1}^s M_i$. For each $i$ let $K_i\subset(M_i)_{\R}$ be a convex body containing zero in its interior, and write $g_i(x)=\inf\{t\ge0:x\in tK_i\}$. For $c_i>0$ let $C:=\{(x_i):\sum_i c_i g_i(x_i)\le1\}$. Then
\[
 \mu(M,C)=\sum_i c_i\mu(M_i,K_i),\qquad S(C)=\sum_i c_i S(K_i).
\]
More precisely, for $0\le D\le\operatorname{rank}M$,
\[
 p_D(C)=\max_{\substack{\sum_i k_i=D\\0\le k_i\le\operatorname{rank} M_i}}\prod_i c_i^{k_i}p_{k_i}(K_i).
\]
\end{lemma}
\begin{proof}
The radius identity is the direct-sum formula of Codenotti, Santos, and Schymura~\cite[Corollary~2.2]{css22}. For each $(x_i)$, its distance to $M$ in the gauge of $C$ equals the sum of $c_i\min_{v_i\in M_i}g_i(x_i-v_i)$. Taking the supremum over the independent $x_i$ proves the first identity.

For a direct product of lattice quotients of ranks $k_i$, the normalized volume of the projected body equals
\[
 \frac{1}{D!}\prod_{i:k_i>0} k_i! c_i^{-k_i}\operatorname{vol}(q_iK_i).
\]
Indeed, $C$ is the convex hull of the bodies $c_i^{-1}K_i$ in the coordinate summands. In the quotient the gauge is again the sum of the quotient gauges. The formula follows by integration over $t_i\ge0$, $\sum_i t_i\le1$, since the sublevel volumes in block $i$ are proportional to $t_i^{k_i}$. Equivalently, successive integrations give $\int_0^1 j t^{j-1}(1-t)^l\d t=j!l!/(j+l)!$. Taking suprema over the independent quotients gives the lower bound for $p_D(C)$.

For the reverse bound, take an arbitrary rank-$D$ quotient $q:M\to M'$. Write $W_i$ for the real span of the images of the first $i$ blocks, $W_0=0$, $N_i=M'\cap W_i$, and $k_i=\dim W_i-\dim W_{i-1}$. Let $C_i:=\operatorname{conv}(\bigcup_{j\le i}q(c_j^{-1}K_j))$ and $C_0:=\{0\}$. In $W_i/W_{i-1}$ the projected body is the image of $c_i^{-1}K_i$. The image lattice of $M_i$ has finite index in $N_i/N_{i-1}$, so the volume of this body normalized by $N_i/N_{i-1}$ is at least $c_i^{-k_i}R_{k_i}(K_i)^{-k_i}$ for $k_i>0$.

If a convex body in dimension $l+j$ has a section $B$ over zero and quotient $Q$ of dimension $j$, its volume is at least $\operatorname{vol}(B)\operatorname{vol}(Q)/\binom{l+j}{j}$. Indeed, at any $y\in tQ$ convexity gives a translate of $(1-t)B$ in the fiber over $y$. Integrating using $\operatorname{vol}(tQ)=t^j\operatorname{vol}(Q)$ gives the bound by the same integral. The normalized measures here multiply since $N_{i-1}$ is primitive in $N_i$. Apply the bound successively to $C_i$, whose section contains $C_{i-1}$. When $k_i=0$ only inclusion is needed. Multiplication gives
\[
 D!\operatorname{vol}_{M'}(qC)\ge\prod_{i:k_i>0} k_i! c_i^{-k_i}R_{k_i}(K_i)^{-k_i}.
\]
This proves the formula for $p_D(C)$.

Order the numbers $c_i b_j(K_i)$ decreasingly, and write $B_D$ for the product of the first $D$, with $B_0=1$. Every product in the maximum for $p_D(C)$ is at most $B_D$, since each individual envelope dominates its data. At the end of a group of equal numbers all included indices in each block form a prefix ending at zero, the last index, or a vertex of its envelope. At these indices the envelope equals its data, so $p_D(C)=B_D$. Between consecutive such endpoints the interpolation of $\log B_D$ is affine. It is therefore exactly $L_C$. Its exponentiated slopes are the pooled numbers, proving the identity for $S(C)$.
\end{proof}

\subsection{The planar projection profile}

In the plane, the envelope retains both the width and the area estimates used to bound the covering radius.

\begin{lemma}\label{lem:flatness_planar_profile}
Every lattice and convex body of rank at most two satisfy $\mu(M,K)\le S(K)$.
\end{lemma}
\begin{proof}
In dimension one the two sides equal $R_1(K)$. In dimension two let $a:=R_1(K)$ and $b:=R_2(K)$. The envelope gives $S(K)=\sqrt2 b$ for $a\le b/\sqrt2$ and $S(K)=a+b^2/(2a)$ otherwise. Let $\lambda$ be the packing scale of $K$. If $\lambda\ge b/\sqrt2$, then the image of $(b/\sqrt2)K$ in the torus has measure $1/2$ by packing, since $\operatorname{vol}_M(K)=b^{-2}$. Two copies cover the torus by Macbeath's sum theorem and compactness, giving $\mu(M,K)\le\sqrt2 b\le S(K)$.

If $\lambda<b/\sqrt2$, apply the lattice basis and compressions in Lemma~\ref{lem:flatness_shaking} after scaling. The diagonal support $(u,v)$ satisfies $\mu(M,K)\le u+v$, $u\le a$, $v\le\lambda$ and $uv\le b^2/2$. Indeed, the first intercept equals the length of the one-dimensional quotient, the second equals $1/\lambda$, and the containing triangle has area at least $b^{-2}$. For $a\le b/\sqrt2$ we obtain $u+v\le\sqrt2 b$. Otherwise $u,v\le a$, and $(a-u)(a-v)\ge0$ gives $u+v\le a+uv/a\le a+b^2/(2a)$.
\end{proof}

\subsection{Amplification of the projection profile}\label{subsec:flatness_amplification}

Taking many weighted copies of one body relates its projection profile to the leading logarithmic constant.

\begin{theorem}\label{thm:flatness_profile_amplification}
Let $U_n$ be the supremum of $\mu(M,K)/R(M,K)$ over lattices and convex bodies of rank $n$. Then
\[
 \lim_{n\to\infty}\frac{U_n}{\log n}=\sup_{M,K}\frac{\mu(M,K)}{S(K)}.
\]
\end{theorem}
\begin{proof}
Writing $T$ for the right hand side, Lemma~\ref{lem:flatness_projection_envelope} gives $U_n\le T h_n$. Conversely fix a rank-$d$ pair $M,K$ and translate $K$ to contain zero in its interior. For $N\ge1$ take $N$ copies of this pair with sum of gauges $\sum_{i=1}^N g_K(x_i)/i$, and denote its unit body by $C_N$. The covering radius is $\mu(M,K)h_N$ by Lemma~\ref{lem:flatness_sum_of_gauges}. The number of pooled slopes $b_j(K)/i$ of size at least $x>0$ is at most $\sum_{j=1}^d\lfloor b_j(K)/x\rfloor\le S(K)/x$. Thus the $D$-th largest pooled slope is at most $S(K)/D$. By the profile formula $p_D(C_N)\le S(K)^D/D!$ and hence $R(M^N,C_N)\le S(K)$. For an arbitrary $n=dN+r$ with $0\le r<d$, append $r$ copies of $[-1,1]$ on $\mathbb Z$, each with gauge coefficient $1/N$. Each adds a single slope $1/(2N)$ to the pooled list, so the number of slopes of size at least $x$ is at most $(S(K)+r/(2N))/x$. The same argument gives $R\le S(K)+r/(2N)$ while the covering radius is at least $\mu(M,K)h_N$. Since $h_N/\log(dN+r)$ tends to one, the lower limit is at least $\mu(M,K)/S(K)$. Taking the supremum proves the identity. The proof of Theorem~\ref{thm:general_subspace_flatness_formal} gives $U_n\le4.771533\log(1+n/B_*)$ for $n\ge2$, so the right side is at most $4.771533$.
\end{proof}

\subsection{Lifting a linear image to a full-rank lattice}\label{subsec:flatness_lift_image}

To lift a covering estimate from a linear image, we shrink the lattice spacing along the kernel.

\begin{lemma}\label{lem:flatness_dense_kernel}
Let $\pi:E\to M_{\R}$ be a surjective linear map, let $L\subset E$ be a convex body, and let $K:=\pi L$ and $d:=\operatorname{rank}M$. There are full-rank lattices $M_t\subset E$ with $\pi M_t=M$ such that, for all sufficiently small $t>0$,
\[
 R_j(L)=R_j(K)\quad(1\le j\le d),\qquad R(M_t,L)=R(M,K).
\]
Here $R_j(L)$ is relative to $M_t$. For $d<j\le\dim E$ one has $R_j(L)\to0$ as $t\downarrow0$, and $\mu(M_t,L)\ge\mu(M,K)$ with $\lim_{t\downarrow0}\mu(M_t,L)=\mu(M,K)$.
\end{lemma}
\begin{proof}
Translate $L$ to contain zero in its interior. Choose a linear right inverse $\sigma$ of $\pi$, a lattice $\Gamma$ of full rank in $\ker\pi$ and its closed centered fundamental parallelepiped $P$. Take $c>0$ with $cP\subset L$ and let $M_t:=\sigma M+t\Gamma$. Projection gives $\mu(M,K)\le\mu(M_t,L)$. For $a>\mu(M,K)$, every $x\in E$ can be written $x=\sigma m+y+z$ with $m\in M$, $y\in aL$ and $z\in\ker\pi$. Since $z\in t\Gamma+tP$, we obtain $\mu(M_t,L)\le a+t/c$. Let $a$ decrease to $\mu(M,K)$.

Fix a rank-$j$ quotient $q:M_t\twoheadrightarrow N$. Set $W=q(\ker\pi)$, $s=\dim W$ and $N_0=N\cap W$. For $s=0$ the quotient factors through $M$ and every such quotient occurs. For $s>0$, the image of $t\Gamma$ spans $W$. Choose $s$ independent images of the scaled basis vectors of $\Gamma$. Their parallelepiped has $N_0$-normalized volume at least one, so $q(cP)$ has $N_0$-normalized volume at least $(c/t)^s$. Modulo $W$ the induced map is a lattice quotient of $M$ onto $N/N_0$. The image of $qL$ there has normalized volume at least $R(M,K)^{-(j-s)}$, with zero-dimensional volume one. By convexity $qL$ contains $(qL+q(cP))/2$. Thus every fiber above half the image in $N_{\R}/W$ contains a translate of $q(cP)/2$. Normalized measures on $N_0$ and $N/N_0$ multiply because $N_0$ is primitive. Integration gives
\[
 \operatorname{vol}_N(qL)\ge2^{-j}(c/t)^s R(M,K)^{-(j-s)}.
\]
For each $j$, the inverse $j$th root tends uniformly to zero over the quotients with $s>0$, since $s$ has only finitely many possible values. For $j\le d$ the quotients with $s=0$ give exactly $R_j(K)>0$. For $j>d$ every quotient has $s>0$. Taking the maximum over $j$ proves the remaining equality.
\end{proof}

\subsection{Classical lattice width}\label{subsec:flatness_classical_width}
To pass from projection bounds to classical flatness, we compare the volume of each quotient with its lattice width.

\begin{theorem}\label{thm:classical_flatness_formal}
Let $M$ be a rank-$n$ lattice and $K$ a convex body in $M_{\R}$. Write
\[
 w_M(K):=\min_{\ell\in M^\vee\setminus\{0\}}
       (\max_{z\in K}\ell(z)-\min_{z\in K}\ell(z)).
\]
The classical flatness constant is the supremum of $w_M(K)$ over
bodies with $\operatorname{int}K\cap M=\varnothing$.
Then
\[
 \mu(M,K)w_M(K)\le \frac{2n}{(n+1)^{1/n}}.
\]
\end{theorem}
\begin{proof}
By Definition~\ref{def:flatness_projection_profile}, the first slope satisfies $b_1(K)=\max_{1\le j\le n}p_j(K)^{1/j}$. We first prove $\mu(M,K)\le(n+1)b_1(K)$. Fix $t>(n+1)b_1(K)$ and $y\in M_{\R}$. Let $D:=y-tK$, so $b_1(D)=b_1(K)/t$. By Lemma~\ref{lem:flatness_inner_approximation} there is a rational polytope $P_0\subset\operatorname{int}D$ with $b_1(P_0)<1/(n+1)$. Choose a smooth projective refinement of its normal fan as in Definition~\ref{def:flatness_toric_model}, and a rational polytope $Q$ with that normal fan and $0\in Q$. For all sufficiently small rational $\eta>0$, the polytope $P=P_0+\eta Q$ lies in $\operatorname{int}D$. Its normal fan is the common refinement of the two fans, hence is smooth. Since $P_0\subseteq P$, we have $b_1(P)\le b_1(P_0)$. On the smooth projective toric variety $X_P$, let $L$ be the ample invariant rational divisor of $P$. For each irreducible $d$-dimensional $W$ meeting the torus, with $d>0$, we have
\[
 L^d\cdot W\ge d!R_d(P)^{-d}\ge b_1(P)^{-d}>(n+1)^d.
\]
The first inequality is Lemma~\ref{lem:flatness_toric_degree}. The second follows from $R_d(P)^d/d!=p_d(P)\le b_1(P)^d$. The last uses $b_1(P)\le b_1(P_0)<1/(n+1)$. Lemma~\ref{lem:flatness_numerical_toric_adjoint} gives a nonzero section of $K_{X_P}+\lceil L\rceil$. If $L=\sum_\rho a_\rho D_\rho$, a character in this space has exponent $u\in M$ with $\langle u,v_\rho\rangle\ge1-\lceil a_\rho\rceil>-a_\rho$ for every ray $\rho$. Thus $u\in\operatorname{int}P\subset D$. This proves the covering bound by taking the infimum over $t$.

Translate $K$ to contain zero in its interior. For $m\ge1$ form the sum of gauges $C_m$ of $m$ copies of $K$ as in Lemma~\ref{lem:flatness_sum_of_gauges}, with all coefficients equal to one. That lemma gives $\mu(M^m,C_m)=m\mu(M,K)$. Since $p_j(K)\le b_1(K)^j$, its product formula gives $p_j(C_m)\le b_1(K)^j$, so $b_1(C_m)\le b_1(K)$. The bound just proved in dimension $mn$ gives $m\mu(M,K)\le(mn+1)b_1(K)$. Divide by $m$ and let $m$ tend to infinity to obtain $\mu(M,K)\le n b_1(K)$.

Let $w:=w_M(K)$. For each rank-$j$ lattice quotient $P'$ of $K$, every nonzero vector of the dual quotient lattice has support value at least $w$ on $P'-P'$. Minkowski's first theorem gives $\operatorname{vol}((P'-P')^\circ)\le(2/w)^j$ in dual lattice measure. The volume-product inequality of Lian and Xue~\cite[Theorem~1.1]{lx26} gives $j!\operatorname{vol}(P')\operatorname{vol}((P'-P')^\circ)\ge j+1$. It follows that
\begin{equation}\label{eq:flatness_width_profile_cap}
 p_j(K)^{1/j}\le \frac{2}{w(j+1)^{1/j}}.
\end{equation}
Combining the two volume bounds gives $j!\operatorname{vol}(P')\ge(j+1)(w/2)^j$. Taking inverse $j$th roots and then the supremum over rank-$j$ quotients gives the display. Since $\log(j+1)/j$ decreases, $w b_1(K)\le2/(n+1)^{1/n}$. Multiplication by $n$ proves the first assertion.

If $\mu(M,K)<1$, choose $r$ strictly between $\mu(M,K)$ and
$1$, and $a\in\operatorname{int}K$. Then the translate
$(1-r)a+rK$ contains a lattice point, since $M+rK$ covers the
ambient space and $M=-M$. This translate lies in
$\operatorname{int}K$. Hence a lattice-free interior implies
$\mu(M,K)\ge1$, giving the upper bound for the flatness constant.

For $n\ge2$, Mayrhofer, Schade, and Weltge~\cite[proof of Theorem~1]{msw22} construct a simplex in $\R^n$ with lattice-free interior and lattice width greater than $2n+3-\sqrt{8n+8}$. For $n=1$, the interval $[0,1]$ has lattice-free interior and width $1=2+3-\sqrt{16}$. Together with the upper bound, this gives $\operatorname{Flt}(n)/n\to2$.
\end{proof}

The width argument uses the following adjunction criterion for subvarieties meeting the open torus.

\begin{lemma}[Numerical adjunction on the open torus]\label{lem:flatness_numerical_toric_adjoint}
Let $X$ be a smooth projective toric variety of dimension $n\ge1$, with open torus $T$, and let $L$ be an ample invariant rational divisor. Suppose there is a real $c>n+1$ such that $L^d\cdot W\ge c^d$ for every positive-dimensional irreducible $W\subseteq X$ meeting $T$, where $d=\dim W$. Then $H^0(X,\mathcal O_X(K_X+\lceil L\rceil))\ne0$.
\end{lemma}
\begin{proof}
Fix $x\in T$. Take a sufficiently large integer $h$ clearing the denominators of $L$ such that $H=hL$ is a very ample Cartier divisor and there is an integer $k$ with $h(n+1)<k<hc$. Set $t=(n+1)/k<1/h$ and $R_j=H^0(X,\mathcal O_X(jH))$. Then $H^d\cdot W>k^d$ for every $W$ in the hypothesis. We apply the valuative argument of OpenAI~\cite[Sections~4--6]{openai26} to these integral section spaces.

For a basis $(s_i)$ of $R_m$ and a nonzero monomial valuation $v$ whose center contains $x$, let $A(v)$ be its log discrepancy and define
\[
 f_m(x):=\inf_{v,(s_i)}\frac{1}{\dim R_m}\sum_i\exp(A(v)/t-v(s_i)/m).
\]
The valuation of a section is computed in a local frame. For a basis adapted to ordinary order at $x$, the lower limit of the mean order divided by $m$ is at least $n(H^n)^{1/n}/(n+1)>n/t$, by~\cite[Eq.~(3.3)]{openai26}. A small fixed multiple of ordinary order therefore gives $f_m(x)\le1-\delta$ for some $\delta>0$ and all sufficiently large $m$. The low-order jet estimate in the proof of~\cite[Lemma~4.2]{openai26} applies at this fixed $t$, since $H$ is very ample. It gives a positive lower bound on $f_m(x)$, and bounds the log discrepancies of minimizing sequences away from zero and infinity uniformly in $m$. The compactness argument of~\cite[Lemma~4.3 and Proposition~4.4]{openai26} then gives attainment. In particular every minimizer has $A(v)\ge a_*>0$, uniformly in $m$. Torus translation preserves $H$ and all the section spaces, so $f_m(y)=f_m(x)$ for $y\in T$.

Let $I_W(j)$ be the dimension of the image of $R_j$ on $W$. In the $H$-embedding a general linear projection of $W$ onto $\mathbb P^d$ is finite of degree $H^d\cdot W\ge k^d$. Set $D_0=k^d$. On its geometric generic fiber, degree-$D_0$ forms separate any $D_0$ distinct points by products of linear forms. The evaluation map on these points has rank $D_0$ after extension to the algebraic closure. Rank is preserved by field extension, so at least $D_0$ of the dehomogenized monomials are independent over $\mathbb C(\mathbb P^d)$. Uniformly in $W$ and for $j\ge D_0$, we have
\begin{equation}\label{eq:flatness_restriction_dimension}
 I_W(j)\ge D_0\binom{j-D_0+d}{d},
 \qquad (d!I_W(j))^{1/d}\ge k(j-D_0).
\end{equation}

For the first inequality, multiply each of the $D_0$ independent forms by the pullbacks of all degree-$(j-D_0)$ monomials on $\mathbb P^d$. The resulting products are linearly independent, as in~\cite[Lemma~5.2]{openai26}. For the second, use $d!\binom{j-D_0+d}{d}=\prod_{i=1}^d(j-D_0+i)\ge(j-D_0)^d$ and $D_0=k^d$.

Take a sequence $m\to\infty$ realizing $\liminf_j f_j(x)$. Suppose infinitely many of these degrees have a minimizing valuation with positive-dimensional center. Pass to a subsequence of fixed center dimension $d>0$. At a general smooth point of the center in $T$, the tangential variation in~\cite[Eq.~(5.10)]{openai26} applies by translation invariance. For the mean tangential order $T_m$, normalized by $m$ and weighted by $\exp(-v(s_i)/m)$, this gives
\begin{equation}\label{eq:flatness_tangential_order_upper}
 T_m\le d/t.
\end{equation}

For the reverse estimate use the transverse slices of initial exponents in~\cite[Section~5.3]{openai26}. Write $b_p(j)=(d!\#G_p(j))^{1/d}$ for the size parameter of the slice with transverse exponent $p$. Eq.~\eqref{eq:flatness_restriction_dimension} gives $b_0(j)\ge k(j-D_0)$. The $H$-embedding supplies the unit cube of tangential exponents in degree $d$. We claim that
\begin{equation}\label{eq:flatness_slice_increment}
 b_p(j+u)\ge b_p(j)+k(u-d-D_0)
\end{equation}
whenever $G_p(j)$ is nonempty and $u\ge d+D_0$. Reserving degree $d$ for the cube leaves degree $u-d$ for the zero slice, where $b_0(u-d)\ge k(u-d-D_0)$. Multiplication of sections and Brunn--Minkowski for the slices thickened by these cubes add this lower bound to $b_p(j)$, as in~\cite[Eq.~(5.14)]{openai26}. Consequently the leading increment in the moment sum in~\cite[Eq.~(5.18)]{openai26} is multiplied by $k$. The section dimension ratios and exponential weights in that sum are unchanged. More explicitly, take $j_i=\lfloor mi/l\rfloor$ for fixed $l\ge2$. The comparison in~\cite[Eq.~(5.20)]{openai26} bounds the weight ratio from below by
\[
 \frac{\dim R_{j_i}}{\dim R_m}\frac{f_{j_i}(x)}{f_m(x)}
       \exp((1-j_i/m)a_*/t).
\]
For $1\le i<l$ the first ratio tends to $(i/l)^n$ and the second has lower limit at least one. Hence
\[
 \liminf T_m\ge dk\int_0^1 s^n\exp((1-s)a_*/t)\d s
       >\frac{dk}{n+1}=\frac d t .
\]
For the first inequality, sum the increments $k(j_{i+1}-j_i-d-D_0)/m$ from Eq.~\eqref{eq:flatness_slice_increment} with the preceding weight bound. Letting $m\to\infty$ and then $l\to\infty$ gives the integral as a Riemann sum limit. The strict inequality uses $a_*>0$, so the exponential exceeds one on $0<s<1$, and $\int_0^1s^n\d s=1/(n+1)$. The equality uses $t=(n+1)/k$. This contradicts Eq.~\eqref{eq:flatness_tangential_order_upper}. Hence in some degree every minimizing valuation has center $x$.

Choose a rational $\nu$ with $t<\nu<1/h$. For a minimizing basis in this degree, the positive supporting coefficients of~\cite[Eq.~(6.3)]{openai26} satisfy $m\sum_i b_i=t$. The rational supporting coefficients of its Lemma~6.1 can therefore be chosen with $m\sum_i b_i^0<\nu$. Apply the extraction and perturbation of~\cite[Eq.~(6.8) and Lemma~6.2]{openai26} with this strict margin. On a smooth projective model $\rho:Y\to X$ they give an effective rational divisor $B$ with simple normal crossings and a nonempty reduced divisor $S$ over $x$. The class $\nu\rho^*H-B$ is nef and big. In fact the coefficient of $\rho^*H$ in the decomposition in Eq.~(6.8) is positive for a sufficiently small perturbation, and the remaining class is nef. The coefficient of $B$ equals the log discrepancy on each component of $S$ and is strictly smaller on every other component meeting $S$.

Let $N:=\lceil L\rceil$. Include the support of $N-L$ in the log resolution used for this construction. Its pullback misses $S$, since $N-L$ is invariant and effective and $x\in T$. For $B'=B+\rho^*(N-L)$ we have
\[
 \rho^*N-B'=(1-h\nu)\rho^*L+(\nu\rho^*H-B).
\]
Substituting the definition of $B'$ gives $\rho^*L-B$, and $H=hL$ gives the displayed decomposition. Its first summand is nef since $h\nu<1$, and the second is nef and big. Kawamata--Viehweg vanishing gives $H^1(Y,\mathcal O_Y(J))=0$ for $J=K_Y+\rho^*N-\lfloor B'\rfloor$. The divisor $J+S-\rho^*(K_X+N)=K_{Y/X}-\lfloor B'\rfloor+S$ is effective near $S$, has coefficient zero along $S$, and its positive part is exceptional. A nonzero fiber value of $K_X+N$ at $x$, multiplied by the canonical section of this relative divisor near $S$, gives a nonzero section on $S$. It lifts to $J+S$ by the vanishing. Its possible poles relative to $\rho^*(K_X+N)$ are exceptional, so normality of $X$ gives a nonzero section of $K_X+N$.
\end{proof}

\subsection{The cost of a dyadic range}\label{subsec:flatness_dyadic_cost}

We group the quotient ranks into dyadic ranges so that each range contributes only its largest projection bound.

\begin{definition}\label{def:flatness_dyadic_ranges}
For $0\le j\le\lfloor\log_2 n\rfloor$, set
\[
 I_j:=\{d\in{\mathbb Z}:2^j\le d<2^{j+1},\ d\le n\},\qquad
 \mathcal R(K):=\sum_{j=0}^{\lfloor\log_2 n\rfloor}\max_{d\in I_j} R_d(K).
\]
\end{definition}

Within one range, the marked point can stay fixed while the dimension of the center decreases.

\begin{lemma}\label{lem:flatness_one_range}
Suppose the marked point stays fixed through a sequence of cuts whose source dimensions satisfy $m\le d<2m$, starting in a variety of dimension $D<2m$ smooth at that point. Under the degree bounds $A_1^d\cdot W\ge d!r_d^{-d}$, let $M_0:=\max_{m\le d<2m}r_d$, taking only dimensions at most $n$. The sum of the discrepancy costs, excluding the $\epsilon$ terms of Eq.~\eqref{eq:flatness_lc_cut}, is at most $7.09 M_0$.
\end{lemma}
\begin{proof}
Write $F_W=(\operatorname{mult}_xW/(A_1^d\cdot W))^{1/d}$. For a cut from discrepancy $b$ to $b'$, let $z:=m/d$ and integrate $mF_W$ over $b'/m\le u\le b/m$. Since $b\le d$, we have $uz\le1$ and $1/2\le z\le1$. The centers lie in the initial smooth germ. We have
\[
 mF_W/M_0\le \mathrm e z\exp h((1-uz)/2,2z-1).
\]
The degree bound and $r_d\le M_0$ give $mF_W/M_0\le m(\operatorname{mult}_x W/d!)^{1/d}$, and $d!\ge(d/\mathrm e)^d$ gives the factor $\mathrm e z$. For the remaining factor, apply Lemma~\ref{lem:flatness_discrepancy_multiplicity}. Since $uz\le b/d$ and $D/d<2z$, monotonicity of $h$ in each argument gives the displayed exponent. For $0<p<1$, weighted arithmetic--geometric mean gives $\exp h(a,c)\le p^{-a}(1-p)^{-c}$. Use $p=1/4$ on $0\le u\le1/2$, $p=1/8$ on $1/2<u\le1$, and $p=1/9$ on $1<u\le2$. For these bounds the function
\[
 z p^{-(1-uz)/2}(1-p)^{-(2z-1)}
\]
increases in $z$ up to $\min(1,1/u)$, with upper endpoint $1$ at $u=0$. Its logarithmic derivative with respect to $z$ is $1/z+(u/2)\log p-2\log(1-p)$. This is at least $\max(1,u)-u\log3+2\log(9/8)>0$ for $0\le u\le2$, as is seen at $u=0,1,2$ using $\mathrm e>8/3$. The discrepancy intervals at the marked point have disjoint interiors. The total cost divided by $\mathrm e M_0$ is therefore at most
\[
 \int_0^{1/2}\frac{4}{3}4^{(1-u)/2}\d u
 +\int_{1/2}^1\frac{8}{7}8^{(1-u)/2}\d u
 +\int_1^2\frac{(9/8)^{2/u-1}}{u}\d u .
\]
Their sum is at most
\[
 \frac{4(2-\sqrt2)}{3\log2}
 +\frac{16(2^{3/4}-1)}{21\log2}
 +\frac78\log2+\frac18 .
\]
The first two terms are the integrals of the respective exponentials. For the third integral, convexity gives $(9/8)^w\le1+w/8$ at $w=2/u-1\in[0,1]$. Its integrand is therefore at most $7/(8u)+1/(4u^2)$, whose integral from $1$ to $2$ is $(7/8)\log2+1/8$. Multiplication by $\mathrm e$ gives less than $7.09$, using $0.69314<\log2<0.69315$, $\sqrt2>1.41421$, $2^{3/4}<1.68180$ and $\mathrm e<2.71829$.
\end{proof}

\subsection{Cutting to an isolated point in dyadic dimension ranges}

Moving to a smooth point at the start of each new range lets us add the costs of the visited ranges.

\begin{lemma}\label{prop:flatness_dyadic_cut}
Let $X$ be a smooth complex projective variety of dimension $n\ge1$, $U$ a nonempty
open subset of $X$, and $A_1$ an ample ${\mathbb Q}$-divisor. Suppose that each
positive-dimensional irreducible closed $W\subset X$ meeting $U$
satisfies $A_1^d\cdot W\ge d! r_d^{-d}$ for $d:=\dim W$ and positive
numbers $r_1,\ldots,r_n$. For every
\[
 T_0>7.09\sum_j \max_{d\in I_j}r_d
\]
there are $x\in U$ and an effective ${\mathbb Q}$-divisor
$\Delta\sim_{\mathbb Q}sA_1$ with $s<T_0$ such that $x$ is an isolated
point of the non-klt locus and the pair is log canonical near $x$.
\end{lemma}
\begin{proof}
Let $M_j:=\max_{d\in I_j}r_d$ and $\gamma:=T_0-7.09\sum_j M_j>0$, using Definition~\ref{def:flatness_dyadic_ranges}. For each cut choose $\epsilon>0$ so that its contribution to Eq.~\eqref{eq:flatness_lc_cut} is less than $\gamma/(2n)$. Start with $W:=X$, $\Delta:=0$, and a closed point $x\in U$. Use Lemma~\ref{lem:flatness_single_cut} until the center has dimension zero or enters a smaller dyadic range.

At entry into a new range, keep the current boundary and let $W_0$ be the current positive-dimensional center. In an open log canonical neighborhood of the previous point, $U\cap W_0$ contains a nonempty open subset of $W_0$. Every center that does not contain $W_0$ meets it in a proper closed subset. Avoid these finitely many subsets and the singular locus of $W_0$. At any remaining closed point $x$, $W_0$ is a center and every center through $x$ contains $W_0$, so $W_0$ is still minimal. Initially $X$ itself is smooth and no change of point is needed.

In a visited range $I_j$ keep the marked point fixed through the cut leaving the range. All source centers in the range lie in its initial center, smooth at that point. Lemma~\ref{lem:flatness_one_range} bounds their total discrepancy cost by $7.09 M_j$. There are at most $n$ cuts because the dimension decreases, so their error terms sum to less than $\gamma/2$. At termination the center is a point and the accumulated boundary has class $sA_1$ with $s<T_0-\gamma/2$.

Apply tie breaking at the singleton $\{x\}$ \cite[Lemma 2.8]{gl24}. It provides a fixed rational $a>0$ and, for every sufficiently small rational $\eta>0$, an effective $E\sim_{\mathbb Q}aA_1$ such that $(1-\eta)\Delta+\eta E$ is log canonical at $x$ with $\{x\}$ its unique center through $x$. Choose $\eta$ so that $(1-\eta)s+\eta a<T_0$. On a log canonical neighborhood the non-klt locus is the finite union of centers, and all the other centers avoid $x$. This makes $x$ isolated in that locus.
\end{proof}

Applying this cutting estimate to the toric model gives a covering bound that retains the dependence on the quotient ranks.

\begin{corollary}\label{cor:flatness_dyadic_radius}
For every lattice $M$ and convex body $K$ of rank $n\ge1$,
\[
 \mu(M,K)\le7.09\mathcal R(K).
\]
\end{corollary}
\begin{proof}
In ranks at most four apply Lemmas~\ref{lem:flatness_small_dimension} and~\ref{lem:flatness_three_four_cover}, with $R(M,K)\le\mathcal R(K)$. In higher ranks apply the toric argument of Lemma~\ref{prop:flatness_toric_interior} to each rational polytope $P$ with $7.09\mathcal R(P)<1$. Take $7.09\mathcal R(P)<T_0<1$. The degree estimates there meet the hypotheses of Lemma~\ref{prop:flatness_dyadic_cut} with $r_d=R_d(P)$. This supplies the isolated point with coefficient below $T_0$ used in the adjunction step, so $\operatorname{int}P$ contains a lattice point. For a general body, apply Lemma~\ref{lem:flatness_inner_approximation} to $y-tK$ as in Theorem~\ref{thm:general_subspace_flatness_formal}, using $t>7.09\mathcal R(K)$ and $\mathcal R(P)\le\mathcal R(K)/(t(1-\delta))$. Letting $t$ decrease proves the claim.
\end{proof}

\subsection{Haar rounding and reverse relative entropy}
\label{subsubsec:flatness_haar_entropy}

A minimum-gauge representative of each torus coset relates the covering estimate to the entropy of the periodized Gibbs law.

\begin{corollary}\label{cor:flatness_reverse_entropy}
Let $M$ be a lattice of rank $n\ge1$ and $K$ a convex body in $M_{\R}$. Fix any $a\in\operatorname{int}K$ and let $g$ be the gauge of
$K-a$. Let $\pi:M_{\R}\to\mathbb T:=M_{\R}/M$ be the quotient,
and let $H$ be Haar probability on $\mathbb T$.
Use Lebesgue measure normalized by $M$. For $\beta>0$, define
the gauge Gibbs law $P_\beta$ and its periodization $h_\beta H$ by
\[
 \d P_\beta(x):=Z_\beta^{-1} e^{-\beta g(x)}\d x,\qquad
 Z_\beta:=\int_{M_{\R}}e^{-\beta g(x)}\d x,\qquad
 h_\beta H:=\pi_*P_\beta .
\]
Write $m(t):=\min_{\pi z=t}g(z)$ and $R:=\max_{1\le d\le n}R_d(K)$.
For every $\beta>0$,
\[
 D(H\Vert h_\beta H)
 \le \beta\int_{\mathbb T}m(t)\d H(t)
 \le 8\mathrm e \beta \mathcal R(K).
\]
In particular, for the natural logarithm and
$\beta_*:=n/(R\log(2n))$, the reverse relative entropy is at most
$8\mathrm e n/\log 2$. The minimum of $D(Q\Vert P_\beta)$ over probability measures $Q$ with $\pi_*Q=H$ equals $D(H\Vert h_\beta H)$.
\end{corollary}
\begin{proof}
The minima are attained since $g$ is continuous and coercive.
The supremum of $m$ equals $\mu(M,K-a)=\mu(M,K)$.
Fixing a lattice enumeration and a bounded half-open fundamental
parallelepiped gives a Borel choice $s(t)$ of a minimizing representative.

The density $h_\beta(u)=Z_\beta^{-1}\sum_{\pi z=u}e^{-\beta g(z)}$
is continuous. The sum converges locally uniformly in a lift of $u$
because $g(z)\ge c\|z\|_2$ for some $c>0$.
For $u,v\in\mathbb T$, translation by $s(v-u)$ maps
the fiber over $u$ bijectively onto the fiber over $v$.
Subadditivity gives $g(z+s(v-u))\le g(z)+m(v-u)$, hence
\[
 h_\beta(v)\ge e^{-\beta m(v-u)} h_\beta(u).
\]
Take $u$ maximizing $h_\beta$. Its value is at least one by
normalization. Integrating the negative logarithm over $v\sim H$
gives the first inequality. Corollary~\ref{cor:flatness_dyadic_radius} and $7.09<8\mathrm e$ give the second.
Finally $1+\lfloor\log_2n\rfloor\le\log(2n)/\log 2$.

There is a coupling realizing the same upper bound for the cost of
lifting Haar measure to $M_{\R}$. Draw $X\sim P_\beta$ and an
independent $U\sim H$. Let $V:=s(U-\pi X)$ and $Y:=X+V$.
Then $\pi Y=U$ and $g(Y-X)=m(U-\pi X)$ almost surely.
Conditional on $X$, the phase $U-\pi X$ is Haar, so $V$ is
independent of $X$. For each fixed displacement $v$,
\[
 D(\mathcal L(X+v)\Vert P_\beta)
 =\beta \E[g(X+v)-g(X)]\le\beta g(v).
\]
For the equality, translate the entropy integral by $v$. At $x+v$ the ratio of the translated density to the Gibbs density is $e^{-\beta g(x)}/e^{-\beta g(x+v)}$. The inequality follows from $g(x+v)\le g(x)+g(v)$. Convexity of relative entropy under mixing gives
$D(\mathcal L(Y)\Vert P_\beta)\le\beta\int m \d H$.
The minimum cost among all Haar lifts is attained by
$\d Q_\beta(x):=\d P_\beta(x)/h_\beta(\pi x)$.
Indeed $\pi_*Q_\beta=H$, and integrating its log density ratio
gives $D(Q_\beta\Vert P_\beta)=D(H\Vert h_\beta H)$.
Data processing gives the matching lower bound for every Haar lift.
\end{proof}

\bibliographystyle{alpha}
\bibliography{ref}

\section*{AI Usage Disclosure}

The authors began working intensively on this problem around the time the authors proved the KLS conjecture (around September 2026) \cite{sz26_kls}. After that, the authors started to work on a series of related problems, including but not limited to the modified log-Sobolev inequality \cite{sz26_mls}, the affine Banach--Mazur distance \cite{sz26_bm}, and single-exponential-time integer linear programming \cite{sz26_ilp}. The authors obtained this result on November 10, 2026. After obtaining this result, the authors continued to explore how the techniques the authors had developed could be applied to solve other problems or improve existing bounds. The authors originally planned to release all the manuscripts in this series together once the authors had resolved most of the problems the authors had set out to study. Having now resolved another problem in this series, the authors have decided to release the present manuscript.

The authors used Codex (GPT-6.0 Astra) and Claude Code (Fable 5.1) to help generate proofs under human guidance.  The authors also use those AI tools to improve the writing of this paper. Title, Abstract and Section 1 of this paper are fully written by humans. In this paper, all of the proofs have been completely rewritten by the authors. All of the proofs have been verified by the authors and AI models.

\end{document}